\documentclass[11pt]{article}

\usepackage[utf8]{inputenc}
\usepackage[T1]{fontenc}
\usepackage{geometry}
\usepackage{amsmath, amssymb, amsfonts}
\usepackage{amsthm}
\usepackage{mathtools}
\usepackage{bbm}        
\usepackage{mathrsfs}   
\usepackage{hyperref}         
\usepackage{xcolor}
\usepackage{mathabx}

\newtheorem{theorem}{Theorem}[section]
\newtheorem{proposition}[theorem]{Proposition}
\newtheorem{lemma}[theorem]{Lemma}
\newtheorem{corollary}[theorem]{Corollary}
\theoremstyle{definition}
\newtheorem{definition}[theorem]{Definition}
\newtheorem{assumption}[theorem]{Assumption}
\newtheorem{remark}[theorem]{Remark}

\newcommand{\Proba}{\mathbb{P}}
\newcommand{\R}{\mathbb{R}}
\newcommand{\EE}{\mathbb{E}}
\newcommand{\E}{\mathbb{E}}

\newcommand{\cP}{\mathcal{P}}

\newcommand{\cW}{\mathcal{W}}

\newcommand{\ds}{\displaystyle} 

\newcommand{\cB}{\mathcal{B}}
\newcommand{\bpi}{\bar \pi}

\newcommand{\bx}{{\bf x}}
\newcommand{\be}{\begin{equation}}
\newcommand{\ee}{\end{equation}}
\newcommand{\ep}{\varepsilon} 
\newcommand{\var}{\mathrm{Var}}

\title{Graphon Mean-Field Limits for Heterogeneous Particle Systems with
State-Dependent Interactions}

\author{
Hamed Amini
\footnote{Center for Applied Optimization, Department of Industrial and Systems Engineering, University of Florida, Gainesville, FL, USA (\href{mailto:aminil@ufl.edu}{aminil@ufl.edu}).}
\and 
Zhongyuan Cao
\footnote{School of Science and Engineering, The Chinese University of Hong Kong (Shenzhen), Shenzhen, Guangdong, 518172, China (\href{mailto:caozhongyuan@cuhk.edu.cn}{caozhongyuan@cuhk.edu.cn}).}
\and 
 Pierre Cardaliaguet 
\footnote{ Ceremade (UMR CNRS 7534), Universit\'e Paris Dauphine-PSL, Place du Mar\'echal De Lattre De Tassigny, 75775 Paris Cedex 16, France.  (\href{mailto:cardaliaguet@ceremade.dauphine.fr}{cardaliaguet@ceremade.dauphine.fr}).}
\and 
Agnès Sulem
\footnote{INRIA  Paris,  48 rue Barrault, CS 61534, 
75647 Paris Cedex 13, France (\href{mailto:agnes.sulem@inria.fr}{agnes.sulem@inria.fr}).}
}

\begin{document}
\date{}
	\maketitle


\begin{abstract}
We study graphon mean-field limits of nonexchangeable interacting diffusions with heterogeneous drift and volatility, which both may depend on a weighted local state-dependent interaction measure. Under uniform boundedness, Lipschitz, ellipticity and moment assumptions, we prove that every sequence admits a subsequence which, after measure-preserving relabelling, converges to a graphon McKean--Vlasov limit. The limiting dynamics, interaction kernel and initial conditions are constructed jointly through a compactness property for colored graphons. We also study the case of sparse inhomogeneous random graphs, constructed through independent sparsification and suitable scaling of interactions. 
\end{abstract}

\section{Introduction} 


The analysis of nonexchangeable interacting particle systems has attracted a lot of interest in the last years. The motivation for this analysis ranges for instance  from Kuramoto-type models to spatially-structured networks of neurons, including opinion formation and crowd
motion.  We refer to the survey papers \cite{APD24, PT22}, and the references therein, for the very large literature on first order  systems, and to \cite{BCW23,BHK25, BCN24,CNP26, CDG20, CDP25, CT24, DGL16, JSZ24,Lu20} for a few (and by no means exhaustive) references for heterogenous particle systems with diffusions. These models are also widely used in the fast developing literature on nonexchangeable mean field games and mean field control problems: see e.g.,  \cite{De17} and \cite{CH19,CH21} for early works on the subject, \cite{ACS2026, LS23, WZZ26} for further developments, and the references in the survey paper \cite{La25}. 

The goal of this paper is to investigate the limit, as the number $N$ of particles tends to infinity, of interacting particle systems of the form, for $i\in [N]:=\{1, \dots, N\}$, 
\be\label{particlesystemintro}
dX^{N,i}_t= b^{N,i}(X^{N,i}_t, M^{N,i}_t)dt + \sigma^{N,i}(X^{N,i}_t, M^{N,i}_t)dB^i_t, \qquad X^{N,i}_0=x^{N,i}_0, 
\ee
where $(x^{N,i}_0)_{i\in [N]}$ are independent random variables on $\R^d$,  $(B^i)_{i\in [N]}$ is a family of standard,  independent and $d-$dimensional Brownian motions, independent of the initial conditions, and the measures $(M^{N,i}_t)_{i\in [N]}$ are given, for each $i$, by the weighted sum
$$
M^{N,i}_t:= \frac{1}{N} \sum_{j=1}^N \xi^N_{ij}(X^{N,i}_t, X^{N,j}_t)\delta_{X^{N,j}_t}.
$$
 The weight $\xi^N_{i,j}: \R^d\times \R^d\to [0,\infty)$ represents the state-dependent interaction between particles $i$ and $j$.
The novelty of this particle system is that the dynamics are allowed to differ from one particle to another. This structure seems natural for particle systems in models in which one knows little on the actual dynamics of each particle and only observes some typical (or statistical) behavior. If one assumes---as we do---uniform bounds and regularity on the data, one should  expect limiting behavior for the particle system (at least up to subsequences): namely, as $N\to\infty$, the system should look like a McKean-Vlasov equation involving a ``type'' of each particle and a graphon for the limit of the weights. This is exactly what we show: let us 
define the label-indexed marginal law on $\R^d\times [0,1]$ by 
$$
\mu^N_t(dx,du) = \sum_{i=1}^N {\bf 1}_{I^{N,i}}(u) \mathcal L( X^{N,i}_t)(dx)du, 
$$
where, for $i\in [N]$,  $I^{N,i}= [(i-1)/N,i/N)$. We explain in our main result (Theorem \ref{theo.main2}) that the limit of the $(\mu^N)$, up to  subsequence and relabeling, is given by the law $\mu$ of a pair $(X,U)$ solution to a McKean-Vlasov equation of the form
\begin{align}\label{McVeqintro}
& dX_t = b(X_t, U, W\mu_t( X_t,U))dt +\sigma(X_t, U, W\mu_t( X_t,U))dB_t, \qquad X_0= \zeta,\notag \\
&  \mathcal L(X_t,U)= \mu_t, 
\end{align} 
where the measure $W\mu_t(x,u)$ is given by 
\begin{align}\label{eq:W}
W\mu_t(x,u):= \int_{\R^d\times [0,1]} W(x,x',u,u') \delta_{x'} \mu_t(dx',u')du',
\end{align}
and where $B$ is a $d-$dimensional Brownian motion, $U$ is uniformly distributed on $[0,1]$ and independent of $B$ and the law of the initial condition $\zeta$ given $U$ is $m_0(dx,U)$. Denoting by $\mathcal M_+(\R^d)$ the set of finite Borel measures on $\R^d$, the dynamics $(b,\sigma):\R^d\times[0,1]\times \mathcal M_+(\R^d)\to \R^d\times \R^{d\times d}$, the graphon  $W:(\R^d)^2\times [0,1]^2\to [0,\infty)$ and the initial distribution $m_0\in \mathcal P_{\rm unif}(\R^d\times [0,1])$ are the limits (again up to subsequence and relabelling, and in a suitable sense) of the $(b^{N,i},\sigma^{N,i})$, the $(\xi^{N,i})$ and the $(x^{N,i}_0)$. 
More precisely we show in Section~\ref{sec:general} that, up to subsequence and relabeling,  
$$
\lim_{N\to\infty}\sup_{t\in [0,T]} \int_0^1 d_{\rm BL}( \mu^N_t(dx,u), \mu_t(dx,u)) du=0, 
$$
where $d_{\rm BL}$ is the bounded-Lipschitz distance on $\mathcal M_+(\R^d)$. \\ 

We also study independent bond percolation (sparsification) of the interaction network. With $\beta_N\to\infty$ and $A_{ij}^N$ Bernoulli with parameter $(\beta_N/N)\pi_{ij}^N$, where $0\leq \pi_{ij}^N\leq\bar{\pi}$, we replace $\xi_{ij}^N/N$ by $A_{ij}^N\xi_{ij}^N/\beta_N$. 
Under global boundedness and Lipschitz assumptions, we prove in Section~\ref{sec:percolation} that the population-averaged squared trajectory error between the percolated system and the system with deterministic mean weights $\pi_{ij}^N\xi_{ij}^N/N$ vanishes.\\

The result described above is related to work on (highly) heterogeneous particle systems, where few assumptions are imposed on the system and where the aim is essentially to describe the form of a limiting solution, which is generally obtained only along a subsequence: we refer, for instance, to the work \cite{JPS25}, in which the agents interact pairwise through a complex map of connections between them, or to \cite{CNP26}, in which the network structure and particle states co-evolve and influence one another. What distinguishes our result from previous works is the possibility of a nonlinear dependence on the graphon, as well as the fact that each particle has its own dynamics. To simplify the discussion, we have avoided seeking the most general result possible: in particular, we consider here only ``standard'' graphons, whose weights remain bounded; moreover, in our system, the interaction weights depend only on the particle positions through fixed functions. The specific structure of our system and these assumptions could be relaxed to a large extent.\\

The proof of our  result mainly relies on two ingredients: first, as we see the collection of dynamics, weights and initial conditions as a colored graphon, we use the compactness property of colored graphons as  developed for instance in \cite{LS10} and then in \cite{ADW23, KLS22, Lo12} for measure valued graphons (or for graphons taking values in dual spaces). Taking advantage of the uniform regularity  of our dynamics, an adaptation of these techniques leads us to obtain the convergence (up to subsequence and relabeling) of our graphons without needing to work with measure valued graphons: see Appendix \ref{sec.appencoloredgr}. Second, in order to pass to the limit in the graphons despite the nonlinearity of the dynamics, we borrow and extend ideas from \cite{LS23}, which investigates mean field games problems involving graphons: see Appendix \ref{sec.appenlemma}.\\

The paper is organized as follows: in Section~\ref{sec:well} we establish the existence of the solution to the McKean-Vlasov equation \eqref{McVeqintro} and prove the convergence of the particle system when the data are well-prepared.  By well-prepared we mean on the one hand that the dynamics $(b, \sigma)$ is given and $(b^{N,i}, \sigma^{N,i})(x,m)=(b,\sigma)(x,U^{N,i}, m)$ with $U^{N,i}$ independent and with uniform law on $I^{N,i}$ and on the other hand that the law of the initial condition $x^{N,i}_0$ given $U^{N,i}$ is $m_0(dx,U^{N,i})$. In Section~\ref{sec:general}, we consider the general system \eqref{particlesystemintro} and show that, under suitable boundedness and regularity assumptions, one can find limits of the dynamics and the weights, and then pass to the limit in the particle system.  Section~\ref{sec:percolation} contains the sparsification extension. Appendices~\ref{sec.appenlemma} and \ref{sec.appencoloredgr} provide the local-measure approximation and compactness proofs.

\paragraph{Notation.} 

Given a Polish space $(E,d)$, we denote by $\mathcal M_+(E)$ the set of (nonnegative) measures on $E$ with a finite mass. We 
endow $\mathcal M_+(E)$ with the bounded-Lipschitz distance $d_{\rm BL}$: 
\begin{equation}\label{eqdef:BL}
d_{\rm BL}(m,m'):= \sup_{\phi} \int_E \phi(m-m')
\end{equation}
where the supremum is taken over the set of $1-$Lipschitz maps $\phi:E\to [-1,1]$. We let $\mathcal P(E)$ be the set of probability measures on $E$ and denote by $\mathcal P_{\rm unif}(E\times [0,1])$ the set of probability measures on $E\times [0,1]$ with second marginal equal to the Lebesgue measure $du$ on $[0,1]$. Recall that any measure $m\in \mathcal P_{\rm unif}(E\times [0,1])$ admits a disintegration of the form $m(dx,du)= m(dx,u)du$. Note that $m(dx,u)$ is a probability measure for a.e. $u$ and the map $u\mapsto m(dx,u)$ is measurable.

\section{The case of well-prepared dynamics} \label{sec:well}

Let $T>0$ be a finite time horizon. We work on a complete probability space $(\Omega, \mathcal{F}, \mathbb{P})$. Let $\mathcal{N}$ denote the collection of all $\mathbb{P}$-null sets. For each $N \in \mathbb{N}$, the $N$ particle system comprises $N$ interacting particles defined in the following way. We define $N$ label variables $(U^{N,i})_{i=1}^N$ on the unit interval $[0,1]$. We will specify the restriction to $(U^{N,i})_{i=1}^N$ later. Let $\mathbf{B}^N:=(B^i)_{i=1}^N$ be $N$ independent $d$-dimensional Brownian motions. Let $(X^{N,i}_0)_{i=1}^N$ be $N$ independent $\R^d$-valued random variables. All $(U^{N,i},X^{N,i}_0, B^i)_{i=1}^N$ are defined on $(\Omega,\mathcal{F},\mathbb{P})$.  We assume that the pairs $(U^{N,i},X^{N,i}_0)$ are independent across $i$ and $(B^i)_{i=1}^N$ are independent of the $N$ particle initial $\sigma$-algebra as $\mathcal{F}_0^N := \sigma(U^{N,i}, X_0^{N,i} : 1 \le i \le N)$. The $N$-particle filtration is $\mathbb{F}^N = (\mathcal{F}_t^N)_{t \in [0,T]}$, where $\mathcal{F}_t^N := \mathcal{F}^N_0\vee \mathcal{F}^{\mathbf{B}^N}_t\vee\mathcal{N}$. 

This part is dedicated to the particle system \eqref{particlesystemintro} when dynamics and initial conditions are well-prepared. Namely, we consider the system 
\begin{equation}\label{eq.particle}
dX^{N,i}_t = b(X^{N,i}_t,U^{N,i}, M^{N,i}_t)dt + \sigma(X^{N,i}_t,U^{N,i}, M^{N,i}_t) dB^i_t,\qquad X^{N,i}_0 =x^{N,i}_0    
\end{equation}
where $M^{N,i}_t$ is defined as
%
\be\label{eq.mainSDE2}
M^{N,i}_t= \frac{1}{N} \sum_{j=1}^N \xi^N_{ij}(X^{N,i}_t, X^{N,j}_t)\delta_{X^{N,j}_t}.
\ee
We work under the following conditions. 
\begin{assumption}\label{assum:1}
On the dynamics and initial condition, we suppose the following: 
\begin{itemize}

\item[(i)] For each $N\in\mathbb{N}$, let $(I^{N,i})_{i=1}^N$ be a measurable partition of $[0,1]$ into sets of equal Lebesgue measure, namely $(I^{N,i})_{i=1}^N$ are disjoint and each $I^{N,i}$ has Lebesgue measure $1/N$. The $(U^{N,i})_{i\in [N]}$ are independent and, for each $i\in [N]$, $U^{N,i}$ is  of uniform law on $I^{N,i}$.

\item[(ii)] The law of $x^{N,i}_0$  given $U^{N,i}$ is $m_0(dx,U^{N,i})$, where $m_0\in \mathcal P_{\rm unif}(\R^d\times [0,1])$ satisfies 
$$
\int_{\R^d\times [0,1]} |x|^2m_0(dx,du) <\infty. 
$$

\item[(iii)] The map $(b,\sigma):\R^d \times [0,1]\times \mathcal M_+(\R^d)\to \R^d\times \R^{d\times d}$ is Borel measurable and bounded, and, for any $u\in [0,1]$, the maps $(x,m)\to (b(x,u,m),\sigma(x,u,m))$ are Lipschitz uniformly w.r.t. $u\in [0,1]$ on $\R^d\times M_+(\R^d)$ (endowed with the $d_{\rm BL}$ distance~\eqref{eqdef:BL}). Moreover, there exists a constant $\lambda > 0$ such that for all $x \in \mathbb{R}^d$, $u \in [0, 1]$, $m \in \mathcal{M}_+(\mathbb{R}^d)$, and any vector $h \in \mathbb{R}^d$, the diffusion matrix $a(x, u, m) = \sigma(x, u, m)\sigma(x, u, m)^\top$ satisfies the uniform ellipticity condition $h^\top a(x, u, m) h \ge \lambda |h|^2$.
\end{itemize}    

For the graphons, we assume the following. 
\begin{itemize}
\item[(iv)] We suppose that the $\xi^N_{i,j}:\R^d\times \R^d\to [0,\infty)$ are uniformly Lipschitz and bounded (uniformly in $N$, $i$, $j$), with  $\xi^N_{ii}\equiv 0$ for any $i\in [N]$. 

\item[(v)] On the behavior of $(\xi^N_{ij})$ as $N\to\infty$, we suppose that,  if we set 

\be\label{notWxi}
W_{\xi^N}(x,y,u,v):= \xi_{ij}^N(x,y) \qquad {\rm if }\;  u\in I^{N,i}, \; v\in I^{N,j}.
\ee
then there is a measurable, uniformly bounded (in $(x,y,u,v)$) graphon $W:(\R^d)^2\times [0,1]^2\to  [0,\infty)$ such that,  for any compact subset $K$ of $\R^d$,
\be\label{HypCvGraphon}
\lim_N \sup_{x,y\in K} \|W_{\xi^N}(x,y,\cdot,\cdot)-W(x,y,\cdot,\cdot) \|_{_{\square}}  =0.
\ee
Moreover, $W$ is uniformly Lipschitz in $(x,y)$: for a.e. $(u,v)\in[0,1]^2$ and all $x,y,x',y'\in\mathbb R^d$, 
$$|W(x,y,u,v)-W(x',y',u,v)| \leq L_W\bigl(|x-x'|+|y-y'|\bigr). 
$$
\end{itemize}
\end{assumption}

Recall that,  see~\cite{LS10, BCLSV08}, given a bounded measurable graphon $w:[0,1]^2\to \R^\ell$ (for $\ell\in \mathbb N$, $\ell\geq 1$), the cut-norm is defined by 
$$
\|w\|_{\square} = \sup_{S,T\subset [0,1]} \Bigl| \int_{S\times T} w(u,u')dudu'\Bigr|.  
$$

The limit of the particle system \eqref{eq.particle} is expected to be the solution $X$ to the McKean-Vlasov equation 
 \begin{align}\label{eq:MKV-SDE}
  &dX_t = b(X_t, U, W\mu_t( X_t,U))dt +\sigma(X_t, U, W\mu_t( X_t,U))dB_t, \qquad X_0= \zeta, \notag\\
  & \mu_t = \mathcal L(X_t,U).
\end{align}
In the system above, $U$ is uniformly distributed on $[0,1]$ and independent of the $d-$dimensional Brownian motion $B$. The law of $\zeta$ given $U$ is $m_0(dx,U)$. We impose that $(U, \zeta)$ is independent of $B$. We define the initial $\sigma$-algebra as $\mathcal{F}_0 := \sigma(U,\zeta)$. Let $(\mathcal{F}^B_t)_{t\ge 0}$ be the natural filtration of $B$. We define the augmented filtration $\mathbb{F} = (\mathcal{F}_t)_{t \in [0,T]}$ given by $\mathcal{F}_t := \mathcal{F}_0\vee\mathcal{F}^B_t\vee \mathcal{N}$. Finally, $W\mu_t(x,u)$ is the measure on $\R^d$ given by 
$$
\langle W\mu_t(x,u), \phi\rangle:= \int_{\R^d\times [0,1]} \phi(y) W(x,y,u,v)  \mu_t(dy,v)dv, \qquad \forall \phi \in C^0_b(\R^d).  
$$
We prove in Lemma \ref{lem.wellposMKV} below that the McKean-Vlasov equation \eqref{eq:MKV-SDE} has a unique solution. 

The aim of the section is to prove the following convergence result: 
\begin{proposition} \label{prop.cv}
Let $(X^{N,i})_{i=1}^N$ be the solution to the interacting particle system \eqref{eq.particle} under Assumption~\ref{assum:1}, and let $(\widetilde{X}^{N,i})_{i=1}^N$ be the solution of the reference particle system
\begin{equation}\label{eq:particle_ref}
d\widetilde X^{N,i}_t = b(\widetilde X^{N,i}_t, U^{N,i}, W\mu_t(\widetilde X^{N,i}_t,U^{N,i}))dt +\sigma(\widetilde X^{N,i}_t, U^{N,i}, W\mu_t(\widetilde X^{N,i}_t,U^{N,i}))dB^i_t, \qquad \widetilde X^{N,i}_0=  x^{N,i}_0
\end{equation}
where $\mu_t$ is given by  \eqref{eq:MKV-SDE}. 
Then we have:
$$
\lim_{N \to \infty} \frac{1}{N} \sum_{i=1}^N \mathbb{E} \Bigl[ \sup_{t \in [0,T]} |\widetilde{X}_t^{N,i} - X_t^{N,i}|^2 \Bigr] = 0.
$$
\end{proposition}
Note that the $(\widetilde X^{N,i})$ are independent and that the law of $\widetilde X^{N,i}_t$ given $U^{N,i}$ is $\mu_t(dx, U^{N,i})$. 

\begin{remark} 
\begin{enumerate}
\item We work here with a general partition $(I^{N,i})$ of $[0,1]$ as this will be useful in the next section. 

\item In the context of well-prepared dynamics, the global boundedness assumptions on $b$ and $\sigma$ can certainly be relaxed.   We refrain from doing so in order to match the setting of the next section. 
\end{enumerate}
\end{remark}

\subsection{A preliminary lemma}

One of the key arguments in the proof of Proposition \ref{prop.cv} is the following lemma, which is adapted from \cite[Theorem~5]{LS23}. Let $E$ be a Polish space and $(\xi_{ij}^N(x,y))_{i,j\in [N]}$ be a family of nonnegative uniformly Lipschitz maps defined on $E\times E$ such that 
$$
\sup_{N,i,j,x,y} |\xi^N_{ij}(x,y)| \leq C.
$$
We also assume that $\xi^N_{ii}\equiv 0$ for any $i\in[N]$. Let us set $W_{\xi^N}$ as in \eqref{notWxi}. We assume that there is a graphon $W:E^2\times [0,1]^2\to \R$ such that, for any compact subset $K$ of $E$, \eqref{HypCvGraphon} holds. 

Fix $\mu\in \mathcal P_{\rm unif}(E\times[0,1])$, i.e., $\mu$ is a probability measure on $E\times[0,1]$, with second marginal equal to the Lebesgue measure on $[0,1]$. We assume in addition the existence of a $\sigma$-finite Borel measure $\bar\rho$ on $E$ such that
\be\label{Hypdomination}
\mbox{\rm for a.e.}\  u\in I, \qquad \mu(dx,u) \ll \bar \rho.
\ee
We consider an independent family  $(X^{N,i},U^{N,i})_{i\in [N]}$ of  random variables where, for each $i\in [N]$, $U^{N,i}$ uniformly distributed on $I^{N,i}$ and where the law of $X^{N,i}$ given $U^{N,i}$ is $\mu(\cdot, U^{N,i})$. Let finally $(X,U)$ be of law $\mu$ and be independent of the $(X^{N,i},U^{N,i})_{i\in [N]}$. For each $i\in [N]$ we define the random measure on $E$ 
$$
M^{N,i}:= \frac{1}{N} \sum_{j=1}^N \xi_{ij}^N(X^{N,i},X^{N,j}) \delta_{X^{N,j}}.
$$
Let also 
\be\label{notWmu}
W\mu(x,u):= \int_{E\times [0,1]} W(x,y,u,v) \delta_y \mu(dy,v)dv. 
\ee

The following is a variation of \cite[Theorem 5]{LS23}.

\begin{lemma}\label{thm.Theo5} Under the assumptions above, for any bounded measurable map $h:E\times [0,1]\times \mathcal M_+(E)\to \R$, such that $m\to h(x,u,m)$ is continuous for any $(x,u)$, we have
$$
\lim_{N\to\infty} \frac{1}{N} \sum_{i=1}^N \E\Bigl[ h(X^{N,i},U^{N,i}, M^{N,i}) \Bigr] = \int_{E\times [0,1]} h(x,u,W\mu(x,u))\mu(dx,u)du. 
$$
\end{lemma}

The proof of the lemma is postponed to Appendix \ref{sec.appenlemma}. 
Note that~\cite{LS23}  deals with graphons $W=W(u,v)$ which are independent of the position and does not require the domination condition \eqref{Hypdomination}. 

\subsection{Well-posedness of the McKean-Vlasov equation}

Here we discuss the existence and the uniqueness of the solution to  \eqref{eq:MKV-SDE}. 

\begin{definition}\label{def:MKV-SDE}
An $\mathbb{F}$-adapted continuous process $X$ is a solution to \eqref{eq:MKV-SDE} if $X$ solves \eqref{eq:MKV-SDE} $\mathbb{P}$-a.s. and 
$$\E[\sup_{t\in[0,T]} |X_t|^2]<\infty.$$
\end{definition}

\begin{lemma}\label{lem.wellposMKV}
    There exists a unique solution $X$ to \eqref{eq:MKV-SDE}. 
\end{lemma}

\begin{proof}
We denote by $\mathfrak{M}$ the subset of
$\mathcal P_{\rm unif}(C^0([0,T],\R^d)\times[0,1])$ consisting of
measures $\mu$ such that
$$
\int_{[0,1]}\int_{C^0([0,T],\R^d)}
\sup_{t\in[0,T]}|x_t|^2\,\mu(dx,u)\,du<\infty,
$$
where $\mu(dx,u)$ denotes the conditional law of the entire path
given the label $u$. We denote by $\mu_{\cdot\wedge t}(u)$ its
pushforward under the restriction map $x\mapsto x|_{[0,t]}$,
and by $\mu_s(u)$ its marginal at time $s$.

Let $\cW_{2,t}$ and $\cW_2$ denote the Wasserstein-2 distances on
$\cP_2(C^0([0,t],\R^d))$ and $\cP_2(\R^d)$, respectively, where
the path space is endowed with the supremum norm. We define, for $\mu^1,\mu^2\in \cP_2(C^0([0,t],\R^d))$, 
$$ 
d_{\mathfrak{M},t}(\mu^1,\mu^2) = \Bigl( \int_{[0,1]} \cW_{2,t}^2 \bigl( \mu^1_{\cdot\wedge t}(u), \mu^2_{\cdot\wedge t}(u) \bigr)\,du \Bigr)^{1/2}. 
$$
We endow $\mathfrak{M}$ with the distance
$$
d_{\mathfrak{M}}(\mu^1,\mu^2) := d_{\mathfrak{M},T}(\mu^1,\mu^2) = \Bigl( \int_{[0,1]} \cW_{2,T}^2\bigl(\mu^1(u),\mu^2(u)\bigr)\,du \Bigr)^{1/2}.
$$
Note that the space $(\mathfrak{M},d_{\mathfrak{M}})$ is complete. We prove existence and uniqueness by Banach's fixed-point
theorem. For a given $\nu\in\mathfrak{M}$, we define
$$
\Phi:\mathfrak{M}\to\mathfrak{M}, \qquad \Phi(\nu):=\mathcal L(X^\nu,U),
$$
where $X^\nu$ is the unique solution of
\begin{align}\label{eq:MKV-SDE-it}
dX_t&=
b(X_t,U,W\nu_t(X_t,U))\,dt +\sigma(X_t,U,W\nu_t(X_t,U))\,dB_t, \qquad X_0=\zeta.
\end{align}
By the boundedness and Lipschitz assumptions on $b$, $\sigma$
and $W$, classical arguments show that \eqref{eq:MKV-SDE-it} admits a
unique solution. Moreover, we have
$
\E\Bigl[\sup_{t\in[0,T]}|X^\nu_t|^2\Bigr]<\infty,
$
and the label marginal of $\mathcal L(X^\nu,U)$ is uniform.
Consequently, $\Phi(\nu)\in\mathfrak{M}$ and $\Phi$ is
well-defined.

Now we show that $\Phi$ is a contraction on $\mathfrak{M}$ with an equivalent metric. Let $\nu^1,\nu^2\in\mathfrak{M}$, and denote their corresponding
solutions of \eqref{eq:MKV-SDE-it} by $X^1$ and $X^2$. By standard SDE estimates, using the Cauchy--Schwarz and BDG
inequalities, for any $t\in[0,T]$,
\begin{align}
\E\Bigl[\sup_{s\in[0,t]}|X_s^1-X_s^2|^2\Bigr]\le & C\E\Bigl[ \int_0^t \Bigl| b(X_s^1,U,W\nu_s^1(X_s^1,U)) -b(X_s^2,U,W\nu_s^2(X_s^2,U)) \Bigr|^2\,ds \Bigr] \notag\\ 
&\quad+ C\E\Bigl[ \int_0^t \Bigl| \sigma(X_s^1,U,W\nu_s^1(X_s^1,U)) -\sigma(X_s^2,U,W\nu_s^2(X_s^2,U)) \Bigr|^2\,ds \Bigr].
\label{eq:x}
\end{align}
By the Lipschitz property of $b$, we obtain
\begin{equation*}
    |b(X_{s}^{1}, U, W\nu_{s}^{1}(X_{s}^{1}, U)) - b(X_{s}^{2}, U, W\nu_{s}^{2}(X_{s}^{2}, U))|^2 \le C \big(|X_{s}^{1} - X_{s}^{2}|^2 + d^2_{\rm BL}(W\nu_{s}^{1}(X_{s}^{2}, U), W\nu_{s}^{2}(X_{s}^{2}, U))\big).
\end{equation*}
The  analogous bound can be obtained for the diffusion. By the uniform boundedness of $W$ and its uniform Lipschitz
continuity in state variables, there exists a constant $C > 0$ such that 
\begin{equation*}
    \sup_{x,u} d^2_{\rm BL}(W\nu_{s}^{1}(x, u), W\nu_{s}^{2}(x, u)) \le C \int_{[0,1]} \mathcal{W}_2^2(\nu_{s}^{1}(v), \nu_{s}^{2}(v)) dv.
\end{equation*}
Using the above in \eqref{eq:x}, we deduce
\begin{equation*}
\mathbb{E}\Bigl[\sup_{s\in[0,t]}|X_{s}^{1}-X_{s}^{2}|^{2}\Bigr] \le C \int_0^t \mathbb{E}\Bigl[\sup_{r\in[0,s]}|X_{r}^{1}-X_{r}^{2}|^{2}\Bigr] ds + C \int_0^t \int_{[0,1]} \mathcal{W}_2^2(\nu_{s}^{1}(v), \nu_{s}^{2}(v)) dv ds.
\end{equation*}
Applying Gronwall's Lemma, we get for any $t\in[0,T]$,
\begin{equation*}
    \mathbb{E}\Bigl[\sup_{s\in[0,t]}|X_{s}^{1}-X_{s}^{2}|^{2}\Bigr] \le C \int_0^t \int_{[0,1]} \mathcal{W}_2^2(\nu_{s}^{1}(v), \nu_{s}^{2}(v)) dv ds.
\end{equation*}
Finally by the definition of Wasserstein distance and the metric $d_{\mathfrak{M},t}, t\in[0,T]$, we have 
\begin{equation}\label{eq:contra}
    d^2_{\mathfrak{M},t}(\Phi(\nu^1), \Phi(\nu^2)) \le \mathbb{E}\Bigl[\sup_{s\in[0,t]}|X_{s}^{1}-X_{s}^{2}|^{2}\Bigr] \le C \int_0^t d^2_{\mathfrak{M},s}(\nu^1, \nu^2)ds.
\end{equation}

Then for $\beta>0$, we define
$$
d_{\mathfrak{M},\beta}(\nu^1,\nu^2):=\sup_{0\le t\le T}e^{-\beta t/2}d_{\mathfrak{M},t}(\nu^1,\nu^2).
$$
Note that we have
$$
e^{-\beta T/2}d_{\mathfrak{M}}(\nu^1,\nu^2) \le d_{\mathfrak{M},\beta}(\nu^1,\nu^2) \le d_{\mathfrak{M}}(\nu^1,\nu^2).
$$
Thus $d_{\mathfrak{M},\beta}$ is an equivalent metric
on $\mathfrak{M}$ and $(\mathfrak{M},d_{\mathfrak{M},\beta})$ is complete. Then by \eqref{eq:contra}, we have for every
$t\in[0,T]$,
\begin{align*}
&e^{-\beta t}
d_{\mathfrak{M},t}^2
\bigl(\Phi(\nu^1),\Phi(\nu^2)\bigr)\le
C\int_0^t e^{-\beta(t-s)}
\Bigl[
e^{-\beta s}d_{\mathfrak{M},s}^2(\nu^1,\nu^2)
\Bigr]\,ds\le
\frac{C}{\beta}(1-e^{-\beta t})
d_{\mathfrak{M},\beta}^2(\nu^1,\nu^2).
\end{align*}
Taking the supremum over $t$, we obtain
\begin{equation}\label{eq:con}
d_{\mathfrak{M},\beta}
\bigl(\Phi(\nu^1),\Phi(\nu^2)\bigr)
\le
\sqrt{\frac{C}{\beta}}\,
d_{\mathfrak{M},\beta}(\nu^1,\nu^2).
\end{equation}
By choosing $\beta>C$, we conclude that $\Phi$ is a contraction on $(\mathfrak{M},d_{\mathfrak{M},\beta})$ hence, Banach's fixed point theorem therefore yields a unique fixed
point $\mu\in\mathfrak{M}$.
\end{proof}

\subsection{Proof of the convergence of the particle system}

\begin{proof}[Proof of Proposition \ref{prop.cv}]  
%
For each $i \in [N]$, we introduce the empirical measure associated with the independent limit processes:
$$
    \widetilde{M}_t^{N,i}:= \frac{1}{N} \sum_{j=1}^N \xi_{ij}^N(\widetilde{X}_t^{N,i}, \widetilde{X}_t^{N,j})\delta_{\widetilde{X}_t^{N,j}}.
$$
By the uniform Lipschitz continuity of the graphon interactions $(x,y) \mapsto \xi_{ij}^N(x,y)$, we have
\begin{align*}
    d_{\rm BL}(\widetilde{M}_t^{N,i}, M_t^{N,i}) &= \sup_{\|\phi\|_{W^{1,\infty}} \le 1} \frac{1}{N} \sum_{j=1}^N \Bigl( \xi_{ij}^N(\widetilde{X}_t^{N,i}, \widetilde{X}_t^{N,j})\phi(\widetilde{X}_t^{N,j}) - \xi_{ij}^N(X_t^{N,i}, X_t^{N,j})\phi(X_t^{N,j}) \Bigr) \\
    &\le C \Bigl( |\widetilde{X}_t^{N,i} - X_t^{N,i}| + \frac{1}{N} \sum_{j=1}^N |\widetilde{X}_t^{N,j} - X_t^{N,j}| \Bigr).
\end{align*}
By the assumptions on coefficients, we obtain for any $t \in [0,T]$,
\begin{align*}
    \mathbb{E}\Bigl[\sup_{s \le t} |\widetilde{X}_s^{N,i} - X_s^{N,i}|^2\Bigr] &\le C \mathbb{E} \int_0^t |b(\widetilde{X}_s^{N,i}, U^{N,i}, W\mu_s(\widetilde{X}_s^{N,i}, U^{N,i})) - b(X_s^{N,i}, U^{N,i}, M_s^{N,i})|^2 ds \\
    &\quad + C \mathbb{E} \int_0^t |\sigma(\widetilde{X}_s^{N,i}, U^{N,i}, W\mu_s(\widetilde{X}_s^{N,i}, U^{N,i})) - \sigma(X_s^{N,i}, U^{N,i}, M_s^{N,i})|^2 ds.
\end{align*}
We sum over $i$ and take the average to get
\begin{align*}
  &  \frac{1}{N} \sum_{i=1}^N \mathbb{E}\Bigl[\sup_{s \le t} |\widetilde{X}_s^{N,i} - X_s^{N,i}|^2\Bigr] \\
  & \quad \le \frac{C}{N} \sum_{i=1}^N \mathbb{E} \int_0^t |b(\widetilde{X}_s^{N,i}, U^{N,i}, W\mu_s(\widetilde{X}_s^{N,i}, U^{N,i})) - b(\widetilde{X}_s^{N,i}, U^{N,i}, \widetilde{M}_s^{N,i})|^2 ds \\
    &\qquad + \frac{C}{N} \sum_{i=1}^N \mathbb{E} \int_0^t |\sigma(\widetilde{X}_s^{N,i}, U^{N,i}, W\mu_s(\widetilde{X}_s^{N,i}, U^{N,i})) - \sigma(\widetilde{X}_s^{N,i}, U^{N,i}, \widetilde{M}_s^{N,i})|^2 ds \\
    &\qquad + C \int_0^t \frac{1}{N} \sum_{i=1}^N \mathbb{E}\Bigl[\sup_{r \in[0,s]} |\widetilde{X}_r^{N,i} - X_r^{N,i}|^2\Bigr] ds.
\end{align*}
Then by Gronwall's Lemma, it follows that
$$
    \frac{1}{N} \sum_{i=1}^N \mathbb{E}\Bigl[\sup_{t \in [0,T]} |\widetilde{X}_t^{N,i} - X_t^{N,i}|^2\Bigr] \le \int_0^T\frac{C}{N} \sum_{i=1}^N \mathbb{E}\Bigl[ h_t(\widetilde{X}^{N,i}_t, U^{N,i}, \widetilde{M}^{N,i}_t) \Bigr]dt =: \int_0^T\kappa^N_t dt,
$$
where the measurable functional $h_t :\R^d \times [0,1] \times \mathcal{M}_+(\mathbb{R}^d) \to \mathbb{R}$ is defined as
\begin{align*}
    h_t(x,u,m) = |b(x, u, W\mu_t(x,u)) - b(x, u, m)|^2 + |\sigma(x, u, W\mu_t(x,u)) - \sigma(x, u, m)|^2.
\end{align*}
 Arguing as in \cite[Section~7]{LS23}, the map $h_t$ is  Borel measurable, and, in view of our assumptions on $b,\sigma$, Lipschitz continuous with respect to $m$ with a Lipschitz constant independent of $x,u$.  Note that 
$$
\kappa^N_t = \frac{C}{N} \sum_{i=1}^N \E \Bigl[ h_t(\widetilde X^{N,i}_t,U^{N,i}, \widetilde M^{N,i}_t) \Bigr]. 
$$
By our assumptions on the uniform ellipticity of $\sigma$, $\mu_t(\cdot, u)$ is absolutely continuous with respect to the Lebesgue measure on $\R^d$ for all $t\in(0,T]$. Note that the Lebesgue measure is $\sigma$-finite. Recalling the construction of the $(\widetilde X^{N,i}, U^{N,i})$, we derive from Lemma \ref{thm.Theo5} that for $t\in[0,T]$,
$$
\lim_N \kappa^N_t = \lim_N \frac{C}{N} \sum_{i=1}^N \E \Bigl[ h_t(\widetilde X^{N,i}_t,U^{N,i}, \widetilde M^{N,i}_t) \Bigr]  =  C \E\Bigl[ h_t(X_t,U, W\mu_t(X_t,U))\Bigr],
$$
where $(X,U)$ is of law $\mu$. Note that 
\begin{align*}
    \mathbb{E}\Bigl[ h_t(X_t, U, W\mu_t(X_t,U)) \Bigr] &= \mathbb{E}|b(X_t, U, W\mu_t(X_t,U)) - b(X_t, U, W\mu_t(X_t,U))|^2  \\
    &\quad + \mathbb{E}|\sigma(X_t, U, W\mu_t(X_t,U)) - \sigma(X_t, U, W\mu_t(X_t,U))|^2 = 0.
\end{align*}
Consequently, $\lim_{N \to \infty} \kappa^N_t = 0$ for all  $t\in(0,T]$. Finally, since $b,\sigma$ are bounded, by dominated convergence theorem, we have
$$
     \frac{1}{N} \sum_{i=1}^N \mathbb{E}\Bigl[\sup_{t \in [0,T]} |\widetilde{X}_t^{N,i} - X_t^{N,i}|^2\Bigr] \le  \int_0^T\kappa^N_t dt \longrightarrow 0,
$$
which establishes the desired convergence.
\end{proof}

\section{The case of general dynamics} \label{sec:general}

 We now come back to our initial system~\eqref{eq.particle} with $M^{N,i}_t$ defined in~\eqref{eq.mainSDE2}.
Let us fix $M>0$ and $L>0$. We denote by $\mathcal B_{M,L}$ the set of maps $(b,\sigma):\R^d\times \mathcal M_+(\R^d)\to \R^d\times \R^{d\times d}$  bounded by $M$ and $L-$Lipschitz continuous with respect to both variables, and such that $\langle \sigma\sigma^Th,h\rangle \geq M^{-1}|h|^2$  for any $h\in \R^d$, and by $\Xi_{M,L}$ the set of maps $\xi:\R^d\times \R^d\to [0,\infty)$ which are bounded by $M$ and $L$ Lipschitz continuous.

Our assumption on the particle system is the following. 
\begin{assumption}\label{assum:2}
For some fixed $M>0$, $L>0$ and $\eta>0$, 
\begin{itemize}
\item[(i)]  {\rm For each $i\in [N]$, the coefficient  $(b^{N,i},\sigma^{N,i})$ belongs $ \mathcal B_{M,L}$}, 
\item[(ii)]  {\rm for each $(i,j)\in [N]^2$,  $(\xi^N_{i,j})$ belong to $\Xi_{M,L}$ and $\xi^N_{ii}\equiv 0$}, 
\item[(iii)]   {\rm the random variables $(x^{N,i}_0)_{i\in [N]}$ are independent and such that}  $\sup_{N,i} \E\Bigl[ |x^{N,i}_0|^{2+\eta}\Bigr] \leq M$. 
\end{itemize}
\end{assumption}

Our main result is the following. 

\begin{theorem}\label{theo.main2}  Let $(X^{N,i})$ solve the particle system~\eqref{particlesystemintro}, with interaction measures defined in~\eqref{eq.mainSDE2}, where the dynamics $(b^{N,i},\sigma^{N,i})$, the interaction terms $(\xi^N_{ij})$ and initial conditions $(x^{N,i}_0)$ satisfy  Assumption~\ref{assum:2}. We set 
$$
\mu^N_t(dx,du)= \mu^N_t(dx,u)du = \sum_{i=1}^N {\bf 1}_{ [(i-1)/N,i/N)}(u) \mathcal L(X^{N,i}_t) (dx)du, \qquad t\in [0,T].
$$
Then there exists a subsequence $(N_k)_k$, measure preserving  bijections $\phi_k:[0,1]\to[0,1]$ and measurable maps $(b,\sigma):\R^d\times [0,1]\times \mathcal M_+(\R^d)\to \R^d\times \R^{d\times d}$, $W:(\R^d)^2\times [0,1]^2\to [0,\infty)$ and a measure $m_0\in \mathcal P_{\rm unif}(\R^d\times [0,1])$ such that the following holds: 
\begin{itemize}
\item[(i)] for a.e. $(u,v)\in[0,1]^2$, $(b,\sigma)(\cdot, u, \cdot) \in \mathcal B_{M,L}$ and $W(\cdot,\cdot,u,v)\in \Xi_{M,L}$, $$\ds \int_{\R^d} |x|^{2+\eta}m_0(dx,u)\leq M;$$ 
\item[(ii)] if $X$ is the solution of the McKean-Vlasov equation
 \begin{align}\label{eq:MKV-SDE2}
  &dX_t = b(X_t, U, W\mu_t( X_t,U))dt +\sigma(X_t, U, W\mu_t( X_t,U))dB_t, \qquad X_0= \zeta, \notag\\
  & \mu_t = \mathcal L(X_t,U).
\end{align}
where $U$ is uniformly distributed on $[0,1]$ and $(U,\zeta)$ is independent of the $d-$dimensional Brownian motion $B$ and the law of $\zeta$, given $U$, is $m_0(dx,U)$, and if  $\mu_t=\mathcal L(X_t,U)$, 
then 
$$
\lim_{k\to\infty}\sup_{t\in[0,T]} \int_0^1 d_{\rm BL} (\mu^{N_k}_t(dx, \phi_k(u)), \mu_t(dx,u))du = 0.
$$
\end{itemize}
\end{theorem}

Recall that the existence and the uniqueness of the solution  $X$ to the McKean-Vlasov equation is given by Lemma \ref{lem.wellposMKV} and $W\mu_t(x,u)$ is defined by~\eqref{eq:W}.

The proof of the theorem is split into two steps: we first discuss the convergence of the data (dynamics $(b^{N,i}, \sigma^{N,i})$, coupling $\xi^{N}_{ij}$ and initial condition $x^{N,i}_0$). Then we show the convergence of the particle system.

\subsection{Convergence  of the data up to relabeling}

The aim of this part is to explain that, up to a subsequence and to relabeling, the data of our particle system \eqref{eq.particle}-\eqref{eq.mainSDE2} converges in a suitable distance. Given $(b^{N,i},\sigma^{N,i})$, $(\xi^N_{ij})$ and $(x^{N,i}_0)$ satisfying  Assumption~\ref{assum:2}, we define $(b^N,\sigma^N):\R^d\times [0,1] \times \mathcal M_+(\R^d) \to \R^d\times \R^{d\times d}$, $W^N:\R^d\times \R^d\times [0,1]\times [0,1]\to [0,\infty)$ and $m^N_0\in \mathcal P_{\rm unif}(\R^d\times [0,1])$ by
\be\label{defbN}
(b^N, \sigma^N)(x,u,m)=  \sum_{i=1}^N {\bf 1}_{ [(i-1)/N,i/N)}(u)(b^{N,i},\sigma^{N,i})(x,m), 
\ee
\be\label{defWN}
W_{\xi^N}(x,y,u,u')= \sum_{i,j=1}^N {\bf 1}_{ [(i-1)/N,i/N)}(u) {\bf 1}_{ [(j-1)/N,j/N)}(u')\xi_{ij}^{ N}(x,y)
\ee
and 
\be\label{defmN0}
m_0^N(dx,du) = \sum_{i=1}^N  {\bf 1}_{ [(i-1)/N,i/N)}(u) \mathcal L(x^{N,i}_0)(dx)du.
\ee
We use the following notation to relabel these data: given maps $f=f(u)$ and $g=g(u,u')$ and a map $\phi:[0,1]\to [0,1]$ (in general measure preserving), we set $f^\phi(u)= f(\phi(u))$ and $g^\phi(u,u')= g(\phi(u),\phi(u'))$. Given a measure $m\in \mathcal P_{\rm unif}(\R^d\times [0,1])$, we define in the same way $m^\phi\in \mathcal P_{\rm unif}(\R^d\times [0,1])$ by 
$$
\int_{\R^d\times [0,1]} h(x,u)m^\phi(dx,u)du= \int_{\R^d\times [0,1]} h(x,u)m(dx,\phi(u))du\qquad \forall  h\in C^0_b(\R^d\times [0,1]).
$$

\begin{lemma}\label{lem.CompactnessUptRelabel} Given $(b^{N,i},\sigma^{N,i})$, $(\xi^N_{ij})$ and $(x^{N,i}_0)$ satisfying  Assumption~\ref{assum:2} for fixed $M,L>0$, there exists a subsequence $(N_k)$, a sequence of measure preserving  bijections $(\phi_k)$, measurable maps $(b,\sigma):\R^d\times [0,1]\times \mathcal M_+(\R^d)\to \R^d\times \R^{d\times d}$, $W:(\R^d)^2\times [0,1]^2\to [0,\infty)$ and a measure $m_0\in \mathcal P_{\rm unif}(\R^d\times [0,1])$ satisfying 
$$
{\rm ess-sup}_{u\in [0,1]} \int_{\R^d} |x|^{2+\eta} m_0(dx,u) \leq M,
$$
such that the following holds: for a.e. $(u,u')\in [0,1]^2$, $(b,\sigma)(\cdot,u,\cdot)$ belongs to $\mathcal B_{M,L}$ and $W(\cdot,\cdot,u,u')$ belongs to $\Xi_{M,L}$, and, for any $K>0$ and any compact subset $\mathcal K$ of $\mathcal M_+(\R^d)$, 
\be\label{lkjrnekjklkj1BIS}
\lim_{k}  \int_0^1 \sup_{ |x|\leq K, \ m\in \mathcal K} \Bigl| (b^{N_k,\phi_k}-b,\sigma^{N_k,\phi_k}-\sigma)(x,u,m)\Bigr| du =0, 
\ee
\be\label{lkjrnekjklkj1BIS2}
\lim_k \sup_{|x|,|y|\leq K} \left\| (W^{\phi_k}_{\xi^{N_k}}-W)(x,y,\cdot,\cdot)\right\|_{\square}=0,
\ee
and  
\be\label{lkjrnekjklkj2}
\lim_k \int_0^1 d_{\rm BL}(m^{N_k,\phi_k}_0(dx,u),m_0(dx,u))du =0.
\ee 
\end{lemma}

 \begin{remark}\label{rmk:INi} Note for later use that the $(b^{N_k,\phi_k}, \sigma^{N_k,\phi_k}, W^{\phi_k}_{\xi^{N_k}}, m^{N_k,\phi_k}_0)$ are  constant in $u$ on  sets of the form  
$I^{N_k,i}=\phi_k^{-1}([(i-1)/N_k, i/N_k))$. As the $\phi_k$ are measure preserving bijections of $[0,1]$, the $(I^{N_k,i})_{i\in [N_k]}$ form a measurable partition of $[0,1]$ and each $I^{N_k,i}$ is of measure $1/N_k$. 
\end{remark}

\begin{proof} The proof relies on Proposition \ref{prop.compactnessgraphonBIS}, stated  in the appendix, which is a variation on the compactness of graphons up to subsequences and relabelings \cite{Lo12}. Let us explain how to adapt  Proposition \ref{prop.compactnessgraphonBIS} to our context (for the notation, we refer to Appendix \ref{sec.appencoloredgr}). We let ${\bf X}= \R^d\times\R^d\times \mathcal M_+(\R^d)$, where $\mathcal M_+(\R^d)$ is the set of finite measures $m$ on $\R^d$, endowed with the bounded-Lipschitz distance. The set $(\mathcal M_+(\R^d), d_{\rm BL})$ is known to be a Polish space, so that ${\bf X}$ is also a Polish space.  We denote by $(x,y,m)$ a generic element of ${\bf X}$ and let $(x_n,y_n,m_n)$ be dense in ${\bf X}$. 

We consider the sequence of colored graphons $({\bf W}^N,{\bf m}^N)$ defined by   
\begin{align*}
{\bf W}^N((x,y,m),u,v) :=& ((b^N, \sigma^N)(x,u,m), W_{\xi^N}(x,y,u, v)), \\
 {\bf m}^N (dx,u)=& m_0^N(dx,u). 
\end{align*}
 Note that the function color ${\bf W}^N$ is valued in $\R^\ell$ with $\ell=d+d^2+1$. 
In view of our assumptions  Assumption~\ref{assum:2}, the $({\bf W}^N,{\bf m}^N)$ belong to a set of the form $\mathcal W$ as in Section \ref{sec.appencoloredgr} for some constant $C_0$ large enough. Then Proposition \ref{prop.compactnessgraphonBIS} states that there exists a subsequence $(N_k)$, a sequence of measure preserving  bijections $(\phi_k)$, and $({\bf W},{\bf m})\in \mathcal W$ such that $({\bf W}^{n_k, \phi_k},{\bf m}^{n_k, \phi_k})$ converges in ${\bf d}_\square$ to $({\bf W},{\bf m})$, where ${\bf d}_{\square}$ is defined by \eqref{def.bfdsquare}.

In particular, we have,  from the definition of ${\bf d}_{\square}$ in \eqref{def.bfdsquare}, 
$$
\lim_k \sup_{S\subset [0,1]} d_{\rm BL}\Bigl( \int_S m^{N_k, \phi_k}_0(dx,u)du, \int_S m_0(dx,u)du, \Bigr)=0.
$$ 
Then Lemma \ref{lem.cvint01} below implies that \eqref{lkjrnekjklkj2} holds. 

 On the other hand, the convergence of $({\bf W}^{n_k, \phi_k},{\bf m}^{n_k, \phi_k})$ to $({\bf W},{\bf m})$ in ${\bf d}_\square$  implies that 
$$
{\bf d}_{\square,W}({\bf W}^{N_k,\phi_k}, {\bf W}):= \sum_{n=1}^\infty 2^{-n}  \max_{r\in [\ell]} d_\square({\bf W}^{N_k,\phi_k}_{r}((x_n,y_n,m_n),\cdot,\cdot),{\bf W}_{ r}((x_n,y_n,m_n),\cdot,\cdot)) \to 0.
$$
Let us check that this limit implies \eqref{lkjrnekjklkj1BIS} and \eqref{lkjrnekjklkj1BIS2}. 
Fix $K>0$ and $\mathcal K$ a compact subset of $\mathcal M_+(\R^d)$. Then, for any $\ep>0$, one can find $R>0$ such that, for any $(x,y,m)\in B_K^2\times \mathcal K$, there is $(x_n,y_n,m_n)$ with $n\leq R$ and $|x_n-x|+|y_n-y|+d_{\rm BL}(m_n,m)\leq \ep$. Then, using the regularity of ${\bf W}$, 
we have for any $r$, 
\begin{align*}
& d_\square({\bf W}^{N_k,\phi_k}_r((x,y,m),\cdot,\cdot),{\bf W}_r((x,y,m),\cdot,\cdot))\\
& \qquad   \leq C\ep + 
d_\square({\bf W}^{N_k,\phi_k}_r((x_n,y_n,m_n),\cdot,\cdot),{\bf W}_r((x_n,y_n,m_n),\cdot,\cdot))\\
& \qquad \leq C\ep +  2^R {\bf d}_{\square,W}({\bf W}^{N_k,\phi_k}, {\bf W}). 
\end{align*}
This implies on the one hand that  
\begin{align*}
\sup_{|x|,|y|\leq K} d_\square(W^{\phi_k}_{\xi^{N_k}}(x,y,\cdot,\cdot),W(x,y,\cdot,\cdot)) & \leq C\ep +  2^R {\bf d}_{\square,W}({\bf W}^{N_k,\phi_k}, {\bf W}). 
\end{align*}
Letting $k\to\infty$ and then $\ep\to 0$  gives \eqref{lkjrnekjklkj1BIS2}.

To prove \eqref{lkjrnekjklkj1BIS}, we first use the regularity of the $(b^{N,i}, \sigma^{N,i})$ to obtain: 
\begin{align*}
& \int_0^1 \sup_{|x|\leq K, \ m\in \mathcal K} | (b^{N_k,\phi_k}-b, \sigma^{N_k,\phi_k}-\sigma)(x,u,m)| du  \\
& \qquad  \leq C\ep+ \int_0^1 \sup_{n\leq R} | (b^{N_k,\phi_k}-b, \sigma^{N_k,\phi_k}-\sigma)(x_n,u,m_n)| du \\ 
& \qquad\leq C\ep + \sum_{n\leq R} \int_0^1 | (b^{N_k,\phi_k}-b, \sigma^{N_k,\phi_k}-\sigma)(x_n,u,m_n)| du. 
\end{align*}
Note that, for any bounded measurable map $f:[0,1]\to \R$, $\|f\|_{\square}  \leq \int_0^1|f(u)|du  \leq 2\|f\|_{\square}$. Therefore, 
\begin{align*}
& \int_0^1 \sup_{|x|\leq K, \ m\in \mathcal K} | (b^{N_k,\phi_k}-b, \sigma^{N_k,\phi_k}-\sigma)(x,u,m)| du  \\
& \qquad \leq  C\ep +  C \sum_{n\leq R}   \max_{r\in [\ell]} d_\square({\bf W}^{N_k,\phi_k}_r((x_n,y_n,m_n),\cdot,\cdot),{\bf W}_r((x_n,y_n,m_n),\cdot,\cdot))  \\ 
& \qquad \leq C\ep +  C 2^R {\bf d}_{\square,W}({\bf W}^{N_k,\phi_k}, {\bf W}). 
\end{align*}
Letting $k\to\infty$ and then $\ep\to 0$  gives \eqref{lkjrnekjklkj1BIS}. 

We finally note that the $(b,\sigma)(\cdot,u,\cdot)$ belong  to $\mathcal B_{M,L}$ for a.e. $u$ because  the $(b^{N_k,\phi_k},\sigma^{N_k,\phi_k})(\cdot,u,\cdot)$ belong to $\mathcal B_{M,L}$ for a.e. $u$, \eqref{lkjrnekjklkj1BIS} holds  and the set $\mathcal B_{M,L}$ is closed  for the locally uniform convergence.  In the same way, the $W(\cdot,\cdot,u,v)$ belong to $\Xi_{M,L}$ because the $W_{\xi^N}(\cdot,\cdot,u,v)$ belong to $\Xi_{M,L}$, \eqref{lkjrnekjklkj1BIS2} holds and  $\Xi_{M,L}$  is convex and compact for the local uniform convergence. 
\end{proof}

Given $m,m'\in \mathcal P_{\rm unif}(\R^d\times [0,1])$, let us set 
$$
d_{\square,BL}(m,m')= \sup_{S\subset [0,1]} d_{\rm BL}( \int_S m'(dx,u)du, \int_S m(dx,u)du).
$$
In the proof we used the following lemma.

\begin{lemma}\label{lem.cvint01} 
Let $(m^n)$ be a sequence in $\mathcal P_{\rm unif}(\R^d\times [0,1])$ such that, for some constant $C>0$, 
$$
\int_{\R^d}|x|^2m^n(dx,u)\leq C\qquad \mbox{\rm for a.e. $u\in [0,1]$.}
$$
Assume that $(m^n)$ converges to $m\in \mathcal P_{\rm unif}(\R^d\times [0,1])$ for the distance $d_{\square,BL}$. 
Then 
$$
\lim_n \int_{[0,1]} d_{\rm BL}(m^n(\cdot,u),m(\cdot,u))du =0.
$$
\end{lemma}

\begin{proof}  Let $\mathcal F$ be the  set of maps on $\R^d$ which are bounded by $1$ and $1-$Lipschitz continuous. 
Note that $\mathcal F$ is compact for the distance 
$$
d_{\mathcal F}(f,f')= \sum_{k\in \mathbb N} 2^{-k} \|f-f'\|_{L^\infty(B_k)}.
$$
We denote by $\widetilde{\mathcal F}$ the set of measurable maps $f:\R^d\times [0,1]\to \R$ such that, for a.e. $u\in [0,1]$, $f(\cdot,u)\in \mathcal F$. Then, recalling our assumption on uniform second order moment of $m^n$ and $m$, we have, for any fixed integer $R>0$, 
\begin{align*}
\int_0^1 d_{\rm BL}(m^n(\cdot, u), m(\cdot,u))du & = \int_0^1 \sup_{f\in \mathcal F} \int_{\R^d} f(x)(m^n(dx,u)-m(dx,u))du\\
& = \sup_{f\in \widetilde{\mathcal F}}  \int_{\R^d\times [0,1]} f(x,u)(m^n(dx,u)-m(dx,u))du  \\ 
& \leq CR^{-2}+ \sup_{f\in \widetilde{\mathcal F}}  \int_{B_R\times [0,1]} f(x,u)(m^n(dx,u)-m(dx,u))du. 
\end{align*}
For $\ep>0$, let $(F_k)_{k\in [K_\ep]}$ (for some large integer $K_\ep$) be a covering of $\mathcal F$ by Borel sets of diameter less than $\ep$ and, for any $k\in [K_\ep]$, fix $f_k\in F_k$. 
For any $f\in \widetilde{\mathcal F}$, we have:
\begin{align*}
& \int_{B_R\times [0,1]} f(x,u)(m^n(dx,u)-m(dx,u))du \\
&\qquad = \sum_{k\in [K_\ep]}  \int_{B_R\times[0,1]} {\bf 1}_{\{ f(\cdot, u)\in F_k\}} f(x,u)(m^n(dx,u)-m(dx,u))du \\ 
&\qquad \leq  \sum_{k\in [K_\ep]}\int_{B_R\times [0,1]} {\bf 1}_{ \{f(\cdot, u)\in F_k\}}   f_k(x)(m^n(dx,u)-m(dx,u))du \\
& \qquad \qquad \qquad + \sum_{k\in [K_\ep]} \int_{B_R\times [0,1]} {\bf 1}_{ \{f(\cdot, u)\in F_k\}}  \|f(\cdot,u)-f_k\|_{L^\infty(B_R)} (m^n(dx,u)+m(dx,u))du \\
&\qquad \leq CR^{-2}+   \sum_{k\in [K_\ep]}\int_{\R^d\times [0,1]} {\bf 1}_{ \{f(\cdot, u)\in F_k\}}   f_k(x)(m^n(dx,u)-m(dx,u))du+ 2(2^R\ep ),
\end{align*}
where, for the last inequality, we used  the bound on the second order moment of $m^n$ and $m$ (for the first term) and the definition of the distance $d_{\mathcal F}$ (for the second one). Note that 
\begin{align*}
& \int_{\R^d\times [0,1]} {\bf 1}_{ \{f(\cdot, u)\in F_k\}}   f_k(x)(m^n(dx,u)-m(dx,u))du \\ 
&  \qquad = \int_{\R^d}   f_k(x)\Bigl(\int_{ \{f(\cdot, u)\in F_k\}} m^n(dx,u)du-\int_{ \{f(\cdot, u)\in F_k\}} m(dx,u))du\Bigr)\\
& \qquad \leq d_{\rm BL}   \Bigl(\int_{ \{f(\cdot, u)\in F_k\}} m^n(dx,u)du, \int_{ \{f(\cdot, u)\in F_k\}} m(dx,u))du\Bigr)\;  \leq \;  d_{\square,BL}  (m^n, m). 
\end{align*}
Collecting the above estimates, we obtain 
\begin{align*}
\int_0^1 d_{\rm BL}(m^n(\cdot, u), m(\cdot,u))du \leq C(R^{-2}+ 2^R\ep)+   K_\ep d_{\square,BL}  (m^n, m). 
\end{align*}
We first let $n\to\infty$, then $\ep\to 0$ and finally $R\to\infty$ to complete the proof. 
\end{proof}

\subsection{The limit in law of the particle system} 

This part is devoted to the proof of the convergence in Theorem \ref{theo.main2}.  Recall the notation $(b^N,\sigma^N)$ in \eqref{defbN}, $W_{\xi^N}$ in \eqref{defWN} and $m^N_0$ in \eqref{defmN0}. Recall that Lemma \ref{lem.CompactnessUptRelabel} states that the $(b^N, \sigma^N)$, $W_{\xi^N}$ and $m^N_0$ converges, up to a subsequence and relabeling, to some $(b,\sigma)$, $W$ and $m_0$. From now on, and without loss of generality, we assume that this convergence holds along the whole sequence and, without relabeling. This means that, for any $K>0$ and any compact subset $\mathcal K$ of $\mathcal M_+(\R^d)$,
\be\label{hypcv1}
\lim_{N\to\infty} \int_{[0,1]} \sup_{|x| \leq K,\ m\in \mathcal K} \Bigl|(b^{N}-b,\sigma^{N}-\sigma)(x,\cdot,m)\Bigr|du=0,
\ee
\be\label{hypcv1bis}
\lim_{N\to\infty} \sup_{|x|, |y|\leq K} \left\|(W_{\xi^N}-W)(x,y,\cdot,\cdot)\right\|_{\square}=0,
\ee
and 
\be\label{hypcv2}
\lim_{N\to\infty} \int_0^1 d_{\rm BL}(m^N_0(dx,u), m_0(dx,u))du=0. 
\ee
 Having in mind  Remark \ref{rmk:INi} (since we work after relabeling), we also assume that the $(b^N, \sigma^N, W_{\xi^N}, m^N_0)$ are constant in $u$ on sets $I^{N,i}$, where, for each $N$, the $(I^{N,i})_{i\in [N]}$ form a  partition  of $[0,1]$ and each $I^{N,i}$ has Lebesgue measure $1/N$. Let us fix $(U^{N,i})_{i\in [N]}$ a family of independent random variables such that $U^{N,i}$ is uniform on $I^{N,i}$.  With these notation, the particle system \eqref{eq.particle}-\eqref{eq.mainSDE2} can be rewritten as 
$$
dX^{N,i}_t= b^{N}(X^{N,i}_t, U^{N,i}, M^{N,i}_t)dt + \sigma^{N}(X^{N,i}_t, U^{N,i}, M^{N,i}_t)dB^i_t, \qquad X^{N,i}_0=x^{N,i}_0, 
$$
where $M^{N,i}_t$ is as in \eqref{eq.mainSDE2}.

In order to proceed, it will be convenient to work with initial random variables $(x^{N,i}_0)$ and $(\widetilde x^{N,i}_0)$ which represent $m^N_0$ and $m_0$ in a suitable way. 

\begin{lemma}\label{lem.definiticond} Under Assumption~\ref{assum:2} (iii) and \eqref{hypcv2}, and extending the probability space $(\Omega, \mathcal{F}, \mathbb{P})$ if necessary, the following holds: for each $N\in \mathbb N$, there exists random variables $(U^{N,i})_{i\in [N]}$, $(x^{N,i}_0)_{i\in [N]}$, $(\widetilde x^{N,i}_0)$ and $(B^i)$ such that: 
\begin{itemize}
\item[(i)] the triples $(x^{N,i}_0, \widetilde x^{N,i}_0,U^{N,i})$ are independent across $i$; the Brownian motions $B^i$ are independent of one another and of all these triples;

\item[(ii)] for each $i\in [N]$, $B^i$ is a standard $d-$dimensional Brownian motion, $U^{N,i}$ has uniform law on $I^{N,i}$,  $x^{N,i}_0$ has law $N \int_{I^{N,i}}m^{N}_0(dx,u )du$ and is independent of $U^{N,i}$, and the law of $\widetilde x^{N,i}_0$ given $U^{N,i}$ is $m_0(dx, U^{N,i})$,
\item[(iii)] and, finally,  
\be\label{xNi0tildexNi0}
\lim_N \E \Bigl[ \frac{1}{N} \sum_{i=1}^N |x^{N,i}_0-\widetilde x^{N,i}_0|^2\Bigr]=0.
\ee
\end{itemize} 
\end{lemma}

From now on we work with the initial conditions, $U^{N,i}$ and Brownian motion defined in the Lemma. Similar to the well-prepared case, we consider the solution  $(\widetilde X^{N,i})$ to the system 
\begin{align*}
& d\widetilde  X^{N,i}_t= b(\widetilde X^{N,i}_t, U^{N,i}, W\mu_t(\widetilde X^{N,i}_t, U^{N,i}))dt + \sigma(\widetilde X^{N,i}_t, U^{N,i}, W\mu_t(\widetilde X^{N,i}_t, U^{N,i}))dB^i_t, \\ 
&\widetilde X^{N, i}_0= \widetilde x^{N,i}_0,
\end{align*}
where $\mu_t=\mathcal L(X_t,U)$ and $X$  is the solution of \eqref{eq:MKV-SDE2}. Note that the conditional law of the solution is
$
\mathcal L(\widetilde X_t^{N,i}\mid U^{N,i})
=\mu_t(\cdot,U^{N,i})
$. Since $U^{N,i}$ has distribution $N\mathbf1_{I^{N,i}}(u)\,du$, the joint law is
$
\mathcal L(\widetilde X_t^{N,i},U^{N,i})(dx,du)
=
N\mathbf1_{I^{N,i}}(u)\,\mu_t(dx,u)\,du.
$ Hence we have
$
\frac1N\sum_{i=1}^N\mathcal L(\widetilde X_t^{N,i},U^{N,i})
=\mu_t.
$ 
By the definition of BL-distance, Theorem \ref{theo.main2} is an immediate consequence of the following proposition.

\begin{proposition}\label{prop.toto} 
Under the same assumptions as in Theorem~\ref{theo.main2}, we have
$$
\lim_{N\to\infty} \frac{1}{N}  \E\Bigl[ \sup_{t\in [0,T]} \sum_{i=1}^N |X^{N,i}_t-\widetilde X^{N,i}_t|^2\Bigr] =0.
$$
\end{proposition} 

The proof of  Proposition  \ref{prop.toto} is mostly a consequence of Proposition \ref{prop.cv}.  Let us first introduce the particle system in which one replaces $(b^N,\sigma^N)$ by $(b,\sigma)$ and the initial condition $(x^{N,i}_0)$ by $(\widetilde x^{N,i}_0)$, while keeping the graphon $\xi^N_{ij}$ fixed at this stage: 
let $(\widehat X^{N,i})$ be the solution to 
$$
d\widehat X^{N,i}_t= b(\widehat X^{N,i}_t, U^{N,i}, \widehat M^{N,i}_t)dt + \sigma(\widehat X^{N,i}_t, U^{N,i}, \widehat M^{N,i}_t)dB^i_t, \qquad \widehat X^{N,i}_0=\widetilde x^{N,i}_0, 
$$
where 
$$
\widehat M^{N,i}_t= \frac{1}{N} \sum_j \xi^N_{ij}(\widehat X^{N,i}_t, \widehat X^{N,j}_t)\delta_{\widehat X^{N,j}_t}.
$$

\begin{lemma}\label{lem.interm} Under the same assumptions as in Theorem~\ref{theo.main2}, we have 
$$
\lim_N  \frac{1}{N} \E\Bigl[\sup_{t\in [0,T]} \sum_{j=1}^N |X^{N,j}_t-\widehat X^{N,j}_t|^2\Bigr] = 0. 
$$
\end{lemma}

\begin{proof} Note for later use that, by our bound on the initial condition and the bound on the dynamics, 
\be\label{boun2momo}
\sup_{t,N,i} (\E\Bigl[ |X^{N,i}_t|^2\Bigr] +\E\Bigl[ |\widehat X^{N,i}_t|^2\Bigr] )\leq C.
\ee
In view of the Lipschitz regularity of the $\xi^N_{ij}$,  we have
\begin{align*}
d_{\rm BL} (M^{N,i}_t, \widehat M^{N,i}_t) \leq C|X^{N,i}_t-\widehat X^{N,i}_t|+\frac{C}{N} \sum_{j=1}^N |X^{N,j}_t-\widehat X^{N,j}_t|.
\end{align*}
Therefore, by standard argument and after using Gronwall's Lemma, 
\begin{align*}
& \frac{1}{N}  \E\Bigl[\sup_{t\in [0,T]} \sum_{j=1}^N |X^{N,j}_t-\widehat X^{N,j}_t|^2\Bigr] \\
& \qquad \leq C\E\Bigl[ \frac{1}{N}  \sum_{j=1}^N |x^{N,j}_0- \widetilde x^{N,j}_0|^2\Bigr]+  C \E\Bigl[ \frac{1}{N} \int_0^T \sum_{j=1}^N |(b^N-b, \sigma^N-\sigma)(\widehat X^{N,j}_t, U^{N,j}, \widehat M^{N,j}_t)|^2 dt\Bigr] .
\end{align*}
Fix $K>0$ and let  $\mathcal K$ be the  subset of measures $ m\in \mathcal M_+(\R^d)$ such that $\int_{\R^d}(1+|x|^2)m(dx)\leq K$. Note that $\mathcal K$ is compact for the bounded-Lipschitz distance. Hence
\begin{align*}
& \E\Bigl[ \frac{1}{N} \int_0^T \sum_{j=1}^N |(b^N-b, \sigma^N-\sigma)(\widehat X^{N,j}_t, U^{N,j}, \widehat M^{N,j}_t)|^2 dt\Bigr]  \\
& \qquad \leq C \E\Bigl[ \frac{1}{N} \sum_{j=1}^N \sup_{|x|\leq K, \; m\in \mathcal K} |(b^N-b, \sigma^N-\sigma)(x, U^{N,j}, m)|^2 \Bigr] \\
&\qquad \qquad+ C \E\Bigl[ \frac{1}{N}   \int_0^T  \sum_{j=1}^N  ({\bf 1}_{|\widehat X^{N,j}_t|\geq K}+ {\bf 1}_{\widehat M^{N, j}_t\notin \mathcal K}) dt\Bigr] \\
& \qquad \leq C \int_0^1  \sup_{|x|\leq K, \; m\in \mathcal K} |(b^N-b, \sigma^N-\sigma)(x,u, m)|du \\
& \qquad \qquad + C\sum_{j=1}^N  \frac{1}{N} \int_0^T   (\Proba\Bigl[|\widehat X^{N,j}_t|\geq K\Bigr]+ \Proba\Bigl[\widehat M^{N, j}_t\notin \mathcal K \Bigr]) dt.
\end{align*}
Note that 
\begin{align*}
\E\Bigl[ \int_{\R^d}(1+|x|^2)\widehat M^{N,i}_t(dx)\Bigr]  & = \E\Bigl[  \frac{1}{N} \sum_{j=1}^N \xi^N_{ij}(\widehat X^{N,i}_t, \widehat X^{N,j}_t) (1+|\widehat X^{N,j}_t|^2)\Bigr] \\ 
& \leq C (1+  \frac{1}{N} \sum_{j=1}^N  \E\Bigl[|\widehat X^{N,j}_t|^2\Bigr]) \leq C.
\end{align*}
Thus, by the previous remark  and \eqref{boun2momo}, 
\begin{align*}
& \frac{1}{N} \E\Bigl[\sup_{t\in [0,T]} \sum_{j=1}^N |X^{N,j}_t-\widehat X^{N,j}_t|^2\Bigr] \\
& \qquad  \leq C\E\Bigl[ \frac{1}{N}  \sum_{j=1}^N |x^{N,j}_0- \widetilde x^{N,j}_0|^2\Bigr]
 + C \int_0^1  \sup_{|x|\leq K, \; m\in \mathcal K} |(b^N-b, \sigma^N-\sigma)(x,u, m)|du 
+ CK^{-1}, 
\end{align*}
and the conclusion follows by assumption \eqref{hypcv1} and \eqref{xNi0tildexNi0} by letting $N\to \infty$ and then $K\to \infty$. 
\end{proof}

Then the proof of Proposition \ref{prop.toto} follows immediately. 

 \begin{proof}[Proof of Proposition \ref{prop.toto}] We know by the assumption \eqref{hypcv1bis} on the convergence of the graphon and  Proposition \ref{prop.cv} that
$$
\lim_{N}  \frac{1}{N} \E\Bigl[\sup_{t\in [0,T]} \sum_{j=1}^N |\widetilde X^{N,j}_t-\widehat X^{N,j}_t|^2\Bigr] = 0.
$$
Combining this with Lemma \ref{lem.interm} proves the result. 
 \end{proof}
 
 \begin{proof}[Proof of Lemma \ref{lem.definiticond}] Once the initial conditions and the $U^{N,i}$ are built, the existence of the Brownian motions $B^i$ is immediate (extending the probability space if necessary). So we now concentrate in building the  $(x^{N,i}_0, \widetilde x^{N,i}_0,U^{N,i})$. As we want the $(x^{N,i}_0, \widetilde x^{N,i}_0,U^{N,i})$ to be independent, we construct them separately. 
 
 Let us fix $i\in [N]$ and set $\mu^{N,i}_0= (N \int_{I^{N,i}}m^{N,i}_0(dx,u )du )\otimes \lambda^{N,i}$ (where $\lambda^{N,i}$ is the uniform distribution on $I^{N,i}$) and $\widetilde \mu^{N,i}_0(B)=Nm_0(B)$ for any Borel subset of $\R^d\times I^{N,i}$. 
 Let us denote by $\ep$ the Levy-Prokhorov distance between $\mu^{N,i}_0$ and $\widetilde \mu^{N,i}_0$:
 $$
\ep = \rho(\mu^{N,i}_0, \widetilde \mu^{N,i}_0) = \inf\{ \eta >0, \; \mu^{N,i}_0(B) \leq \widetilde \mu^{N,i}_0(B^\eta)+\eta\qquad \forall B\;\mbox{\rm Borel subset of $\R^d\times I^{N,i}$}\},
 $$
 where $B^\eta= \{(x,u)\in \R^d\times I^{N,i}, \; dist((x,u),B)<\eta\}$. 
By the Strassen-Dudley Theorem \cite{St65, Du18} there exists random variables $(x^{N,i}_0, \widehat U^{N,i})$ and $(\widetilde x^{N,i}_0, U^{N,i})$ with respective laws $\mu^{N,i}_0$ and $\widetilde \mu^{N,i}_0$ such that 
$$
\Proba\Bigl[ |(x^{N,i}_0, \widehat U^{N,i})- (\widetilde x^{N,i}_0, U^{N,i})| >\ep\Bigr] < \ep.
$$
By construction, $x^{N,i}_0$ has law $(N \int_{I^{N,i}}m^{N,i}_0(dx,u )du)$ and $(\widetilde x^{N,i}_0,U^{N,i})$ has law $\widetilde \mu^{N,i}_0$, so that $U^{N,i}$ is uniformly distributed over $I^{N,i}$, while, by disintegration, the law of $\widetilde x^{N,i}_0$ given $U^{N,i}$ is  $m_0(dx,U^{N,i})$. We now estimate the distance between $x^{N,i}_0$ and $\widetilde x^{N,i}_0$. We have
\begin{align*}
& \E\Bigl[ |x^{N,i}_0-\widetilde x^{N,i}_0|^2\Bigr] \leq \E\Bigl[ |x^{N,i}_0-\widetilde x^{N,i}_0|^2{\bf 1}_{|(x^{N,i}_0, \widehat U^{N,i})- (\widetilde x^{N,i}_0, U^{N,i})| >\ep}  \Bigr] +\ep^2 \\
& \qquad \leq \E\Bigl[ |x^{N,i}_0-\widetilde x^{N,i}_0|^{2+\eta}\Bigr]^{2/(2+\eta)} \Proba\Bigl[ |(x^{N,i}_0, \widehat U^{N,i})- (\widetilde x^{N,i}_0, U^{N,i})| >\ep\Bigr]^{\eta/(2+\eta)} +\ep^2 \\
& \qquad \leq C \ep^{\eta/(2+\eta)}+ \ep^2 \; \leq \; C\ep^{\eta/(2+\eta)},
\end{align*}
where $C$ depends only on the upper bound on moment of order $2+\eta$ of $x^{N,i}_0$ and $\widetilde x^{N,i}_0$, and thus can be chosen independently of $N$ and $i$. 

Recall the following relation between the Levy-Prokhorov distance and the bounded-Lipschitz distance \cite[Corollary 2 and 3]{Du10}: 
$$
\frac12 d_{\rm BL}(\mu,\nu) \leq \rho(\mu,\nu)  \leq \sqrt{\frac32 d_{\rm BL}(\mu,\nu)}
$$
This shows that, for any $i$, 
$$
\E\Bigl[ |x^{N,i}_0-\widetilde x^{N,i}_0|^2\Bigr] \leq C \Bigl(d_{\rm BL}(\mu^{N,i}_0, \widetilde \mu^{N,i}_0)\Bigr)^{\eta/(4+2\eta)}, 
$$
where 
\begin{align*}
d_{\rm BL}(\mu^{N,i}_0, \widetilde \mu^{N,i}_0) &=\sup_{\phi:\R^d\times I^{N,i}\to [-1,1], \; 1-{\rm Lipschitz}} \int_{\R^d\times I^{N,i}} \phi(x,u)(\mu^{N,i}_0-\widetilde \mu^{N,i}_0)(dx,du) \\ 
&  \leq  \int_{I^{N,i}} d_{\rm BL} (\mu^{N,i}_0(dx,u), \widetilde \mu^{N,i}_0(dx,u))du \\
&  =  N \int_{I^{N,i}} d_{\rm BL} (m^N_0(dx,u) , m_0(dx,u))du .
\end{align*}
Thus, by H\"{o}lder's inequality,  
\begin{align*}
\E\Bigl[ \frac{1}{N} \sum_{i=1}^N |x^{N,i}_0-\widetilde x^{N,i}_0|^2\Bigr] & \leq \frac{C}{N} \sum_{i=1}^N \Bigl( N \int_{I^{N,i}} d_{\rm BL} ( m^N_0(dx,u), m_0(dx,u))du \Bigr)^{\eta/(4+2\eta)}\\ 
& \leq \frac{CN^{\eta/(4+2\eta)}}{N} \Bigl(  \sum_{i=1}^N  \int_{I^{N,i}} d_{\rm BL} ( m^N_0(dx,u), m_0(dx,u))du \Bigr)^{\eta/(4+2\eta)} N^{1-\eta/(4+2\eta)}\\
& = C \Bigl(   \int_{[0,1]} d_{\rm BL} ( m^N_0(dx,u), m_0(dx,u))du \Bigr)^{\eta/(4+2\eta)}. 
\end{align*}
By \eqref{hypcv2}, the proof is complete. 
\end{proof}

\section{Independent sparsification} \label{sec:percolation}

The previous results also extend to sparse inhomogeneous random graphs, provided that the degree scale $\beta_N$ diverges. We independently percolate the edges, with the edge indicators independent of the initial conditions and Brownian motions, and normalize the interaction sum by some degree scale parameter $\beta_N$. We then compare the resulting sparsified system with the finite particle system obtained by replacing each edge indicator by its expectation. Related sparse graph limits for interacting diffusion systems have been studied in several settings; see e.g.,~\cite{BCW23,bhamidi2019weakly, oliveira2019interacting}.

Let $\beta_N\to\infty$ and let $(A_{ij}^N)_{i,j\in[N]}$ be independent Bernoulli random variables with 
$$\Proba(A_{ij}^N=1)=\frac{\beta_N}{N}\pi_{ij}^N, \qquad 0\leq \pi_{ij}^N\leq \bar\pi,$$ 
where we assume $\bpi>0$ and $\beta_N\bar\pi\leq N$ for all $N$ sufficiently large. We replace the term $\xi_{ij}^N/N$ in the interaction term~\eqref{eq.mainSDE2} by $A_{ij}^N\xi_{ij}^N/\beta_N$. The Erd\"os-R\'enyi random graph model corresponds to homogeneous percolation with $\pi_{ij}^N=1$. 

Define, for each $i\in[N]$, the local interaction measures 
\begin{align} 
\widecheck M_t^{N,i}:=& \frac{1}{\beta_N}\sum_{j=1}^N A_{ij}^N \xi_{ij}^N\bigl(\widecheck X_t^{N,i},\widecheck X_t^{N,j}\bigr) \delta_{\widecheck X_t^{N,j}}, \label{eq:sparse-local}\\ 
\widebar M_t^{N,i}:=& \frac{1}{N}\sum_{j=1}^N \pi_{ij}^N \xi_{ij}^N\bigl(\widebar X_t^{N,i},\widebar X_t^{N,j}\bigr) \delta_{\widebar X_t^{N,j}}, \label{eq:mean-local} 
\end{align} 
where the particle systems $(\widecheck X^{N,i})$ and $(\widebar X^{N,i})$ are driven by the same Brownian motions $(B^i)$ and start from the same initial states: 
\begin{align} 
d\widecheck X_t^{N,i}=& b^{N,i}\bigl(\widecheck X_t^{N,i},\widecheck M_t^{N,i}\bigr)\,dt + \sigma^{N,i}\bigl(\widecheck X_t^{N,i},\widecheck M_t^{N,i}\bigr)\,dB_t^i, \label{eq:sparse-system}\\ 
d\widebar X_t^{N,i}=& b^{N,i}\bigl(\widebar X_t^{N,i},\widebar M_t^{N,i}\bigr)\,dt + \sigma^{N,i}\bigl(\widebar X_t^{N,i},\widebar M_t^{N,i}\bigr)\,dB_t^i, \label{eq:mean-system}\\ 
\widecheck X_0^{N,i}=& \widebar X_0^{N,i}=x_0^{N,i}. \nonumber 
\end{align} 

Since $\EE[A_{ij}^N]/\beta_N=\pi_{ij}^N/N$, the system~\eqref{eq:mean-system} uses the deterministic mean interaction weights and, by the independence assumptions, $(\widebar X^{N,i})$ is independent of the sampled graph $(A_{ij}^N)$.

We assume that the coefficients $(b^{N,i},\sigma^{N,i})$, the interaction weights $(\xi_{ij}^N)$, and the initial states $(x_0^{N,i})$ satisfy Assumption~\ref{assum:2}. Since $0\leq\pi_{ij}^N\leq\bar\pi$, the mean interaction weights $(\pi_{ij}^N\xi_{ij}^N)$ satisfy the same uniform boundedness and Lipschitz conditions, with possibly different constants.

\begin{theorem}\label{prop:sparsification} 
Suppose that Assumption~\ref{assum:2} holds. Let $(\widecheck X^{N,i})$ and $(\widebar X^{N,i})$ solve \eqref{eq:sparse-system} and \eqref{eq:mean-system}. Then there exists a constant $C>0$, depending only on $T,d,\eta,M,L,\bar\pi$, such that 
\begin{equation}\label{eq:sparsification-error} 
\frac{1}{N}\sum_{i=1}^N \mathbb E\!\left[ \sup_{t\in[0,T]} \left|\widecheck X_t^{N,i}-\widebar X_t^{N,i}\right|^2 \right] \leq C\,\beta_N^{-\frac{2(2+\eta)} {(2+\eta)(d+2)+2d}}. 
\end{equation} 
The expectation is taken over the random graph, the initial states, and the Brownian motions. 
\end{theorem}

\begin{proof}
We suppress the dependence on $N$ for notational simplicity. Boundedness and the BDG inequality give
\begin{align}\label{ineq:moment}
\sup_i\EE\Bigl[\sup_{t\leq T}|\widebar X_t^i|^{2+\eta}\Bigr] \leq C, \qquad 
\sup_i\EE\Bigl[\sup_{t\leq T}|\widecheck X_t^i-\widebar X_t^i|^2 \,\mid \, A\Bigr] \leq C.
\end{align}
Let $\beta \geq 1, \bpi>0, D_i^+:=\sum_j A_{ij}/\beta, D_i^-:=\sum_j A_{ji}/\beta$ and  $\cB:=\{i\in[N]:D_i^+>e\bpi \text{ or }D_i^->e\bpi\}$.  
We first bound $\Proba(i\in \cB)$. Since
$$\EE\bigl[e^{\beta D_i^\pm}\bigr]\leq\prod_j(1+(e-1)\bpi \beta/N)\leq e^{(e-1)\bpi \beta},$$
by a union bound and exponential Markov inequality,
$$\Proba(i\in \cB)\leq 2e^{-e\bpi\beta}e^{(e-1)\bpi \beta}=2e^{-\bpi \beta}.$$ 
Moreover, we have the following inequalities: 
$$\EE[D_i^\pm]\leq \bpi, \qquad \var(D_i^\pm)\leq \bpi/\beta, \qquad \EE[(1+D_i^\pm)^2]\leq (1+\bpi)^2+\bpi.$$ 
Thus by Cauchy–Schwarz, we get
$$
\EE \Bigl[\frac 1 N \sum_{i\in\cB} (1+D_i^\pm)\Bigr] \leq \frac 1 N \sum_{i=1}^N \bigl(\EE\bigl[(1+D_i^\pm)^2\bigr]\bigr)^{1/2} \Proba(i\in\cB)^{1/2} \leq \sqrt{2\bigl((1+\bpi)^2+\bpi\bigr)} e^{-\bpi\beta/2} \leq C e^{-\bpi\beta/2}
. 
$$

Set $e^A_i(t):= \EE\Bigl[ \sup_{s\leq t}|\widecheck X_s^i-\widebar X_s^i|^2 \,\mid\,A\Bigr]$. We need to bound 
$$\sum_{i=1}^N \EE \bigl[e^A_i(T)\bigr]=
\sum_{i=1}^N \EE\Bigl[ \sup_{t\leq T}|\widecheck X_t^i-\widebar X_t^i|^2 \Bigr].$$

The bound~\eqref{ineq:moment} gives $e_i^A(t)\leq C$ for every $i$ and $t\leq T$, uniformly in $A$.
The conditional BDG inequality and the Lipschitz assumptions on $b$ and $\sigma$, imply
\begin{align} 
e^A_i(t) &\leq C\Bigl(\int_0^t \EE\Bigl[ \bigl| b^i(\widecheck X_s^i,\widecheck M_s^i) - b^i(\widebar X_s^i,\widebar M_s^i) \bigr|^2 \mid A\Bigr] ds+ \int_0^t \EE\Bigl[ \bigl\| \sigma^i(\widecheck X_s^i,\widecheck M_s^i) - \sigma^i(\widebar X_s^i,\widebar M_s^i) \bigr\|_{\rm HS}^2 \mid A\Bigr] ds\Bigr) \nonumber
\\ &\leq C\int_0^t \EE\Bigl[ |\widecheck X_s^i-\widebar X_s^i|^2 + d_{\rm BL}(\widecheck M_s^i,\widebar M_s^i)^2 \,\mid\,A\Bigr]\,ds \nonumber
\\ &\leq C\int_0^t \Bigl(e^A_i(s) + \EE\Bigl[d_{\rm BL}(\widecheck M_s^i,\widebar M_s^i)^2 \,\mid\,A\Bigr]\Bigr)\,ds. \label{eq:eiA}
\end{align}

Define the signed measure 
$$\Delta_i(t):= \sum_{j=1}^N \left(\frac{A_{ij}}{\beta}-\frac{\pi_{ij}}{N}\right) \xi_{ij}(\widebar X_t^i,\widebar X_t^j) \delta_{\widebar X_t^j}. $$

Since $\widebar X_t=(\widebar X_t^1,\ldots,\widebar X_t^N)$ is independent of $A$, independence of the edge indicators and boundedness of $\xi_{ij}$ give, for every bounded measurable $f$, 
$$\EE\Bigl[ |\langle\Delta_i(t),f\rangle|^2 \,\mid\,\widebar X_t\Bigr] = \frac{1}{N\beta}\sum_{j=1}^N \pi_{ij}\left(1-\frac{\beta\pi_{ij}}{N}\right) \xi_{ij}(\widebar X_t^i,\widebar X_t^j)^2 |f(\widebar X_t^j)|^2 \leq \frac{C}{N\beta} \sum_{j=1}^N |f(\widebar X_t^j)|^2.$$ 

Fix $R\geq1, \epsilon\in (0,1]$, and partition $B_R:=\{x\in \R^d:|x|\leq R\}$ into $J\leq C(1+R/\epsilon)^d$ Borel sets $C_1,\ldots,C_J$ of diameter at most $\epsilon$. 
Choose $z_k\in C_k$ for each $k$.

For every bounded Lipschitz test function $f$ with $\|f\|_\infty\leq1$ and $\operatorname{Lip}(f)\leq1$, we have 
$$
\langle\Delta_i(t),f\rangle = \sum_{k=1}^J f(z_k)\Delta_i(t)(C_k) + \sum_{k=1}^J \int_{C_k}\bigl(f(y)-f(z_k)\bigr)\,\Delta_i(t)(dy)+ \int_{B_R^c}f(y)\Delta_i(t)(dy). 
$$

Since $|f(y)-f(z_k)|\leq\epsilon$ for $y\in C_k$ and the interaction weights are uniformly bounded, 

\begin{align*} 
\|\Delta_i(t)\|_{\rm BL}\leq& \sum_{k=1}^J|\Delta_i(t)(C_k)| + C\epsilon\sum_{j=1}^N \Bigl|\frac{A_{ij}}{\beta}-\frac{\pi_{ij}}{N}\Bigr| + C\sum_{j=1}^N \Bigl|\frac{A_{ij}}{\beta}-\frac{\pi_{ij}}{N}\Bigr| \mathbf 1_{\{|\widebar X_t^j|>R\}}\\ 
\leq& \sum_{k=1}^J |\Delta_i(t)(C_k)| + C\epsilon(D_i^++\bpi) + C\sum_{j=1}^N \Bigl(\frac{A_{ij}}{\beta}+\frac{\pi_{ij}}{N}\Bigr) \mathbf 1_{\{|\widebar X_t^j|>R\}}. 
\end{align*}
By Cauchy--Schwarz, the conditional variance formula above, and $\sum_{k=1}^J\mathbf 1_{C_k}=\mathbf 1_{B_R}$, 
$$
\EE\Bigl[ \Bigl(\sum_{k=1}^J|\Delta_i(t)(C_k)|\Bigr)^2 \,\mid\,\widebar X_t\Bigr] \leq J\sum_{k=1}^J \EE\Bigl[ |\Delta_i(t)(C_k)|^2 \,\mid\,\widebar X_t\Bigr] \leq \frac{CJ}{N\beta} \sum_{j=1}^N \mathbf 1_{\{|\widebar X_t^j|\leq R\}} \leq \frac{CJ}{\beta}. 
$$
Moreover, 
$$
\EE[(D_i^++\bpi)^2] = \operatorname{Var}(D_i^+) + \bigl(\EE[D_i^+]+\bpi\bigr)^2 \leq \frac{\bpi}{\beta}+4\bpi^2 \leq C.
$$

For the tail term, conditional independence gives 
\begin{align*} 
\EE\Bigl[ \Bigl( \sum_{j=1}^N \bigl(\frac{A_{ij}}{\beta}+\frac{\pi_{ij}}{N}\bigr) \mathbf 1_{\{|\widebar X_t^j|>R\}} \Bigr)^2 \,\Bigm|\,\widebar X_t\Bigr]=& \frac{1}{N\beta} \sum_{j=1}^N \pi_{ij}\Bigl(1-\frac{\beta\pi_{ij}}{N}\Bigr) \mathbf 1_{\{|\widebar X_t^j|>R\}} + 4\Bigl( \frac1N\sum_{j=1}^N \pi_{ij}\mathbf 1_{\{|\widebar X_t^j|>R\}} \Bigr)^2\\ \leq& \left(\frac{\bpi}{\beta}+4\bpi^2\right) \frac1N\sum_{j=1}^N \mathbf 1_{\{|\widebar X_t^j|>R\}} \leq \frac{C}{N}\sum_{j=1}^N \mathbf 1_{\{|\widebar X_t^j|>R\}}. 
\end{align*}

Taking expectations and applying the $(2+\eta)$th-moment bound with~\eqref{ineq:moment} yields 
$$
\EE\Bigl[ \Bigl( \sum_{j=1}^N \Bigl(\frac{A_{ij}}{\beta}+\frac{\pi_{ij}}{N}\Bigr) \mathbf 1_{\{|\widebar X_t^j|>R\}} \Bigr)^2 \Bigr]
\leq \frac{C}{N}\sum_{j=1}^N \Proba(|\widebar X_t^j|>R) \leq \frac{C}{NR^{2+\eta}}\sum_{j=1}^N \EE|\widebar X_t^j|^{2+\eta} \leq CR^{-(2+\eta)}. 
$$
Squaring the bound on $\|\Delta_i(t)\|_{\rm BL}$ and combining these estimates, we obtain 
\begin{equation} \label{eq:BL-fluctuation} 
\sup_{i,t\leq T}\EE\|\Delta_i(t)\|_{\rm BL}^2 \leq C\left(\frac{J}{\beta}+\epsilon^2+R^{-(2+\eta)}\right) \leq C\left( \frac{(1+R/\epsilon)^d}{\beta}+\epsilon^2+R^{-(2+\eta)} \right). 
\end{equation}

Similarly, by boundedness and Lipschitz continuity of $\xi_{ij}$, 
\begin{align*} 
d_{\rm BL}(\widecheck M_t^i,\widebar M_t^i) &\leq C\sum_j \frac{A_{ij}}{\beta} \Bigl( |\widecheck X_t^i-\widebar X_t^i| + |\widecheck X_t^j-\widebar X_t^j| \Bigr) + \|\Delta_i(t)\|_{\rm BL}\\ &= C D_i^+|\widecheck X_t^i-\widebar X_t^i| + C\sum_j \frac{A_{ij}}{\beta}|\widecheck X_t^j-\widebar X_t^j| + \|\Delta_i(t)\|_{\rm BL}. 
\end{align*}

For $i\notin\cB$, weighted Cauchy--Schwarz and $D_i^+\leq e\bpi$ give 
\begin{align*} 
\Bigl( \sum_j \frac{A_{ij}}{\beta}|\widecheck X_t^j-\widebar X_t^j| \Bigr)^2 \leq \Bigl(\sum_j \frac{A_{ij}}{\beta}\Bigr) \sum_j \frac{A_{ij}}{\beta}|\widecheck X_t^j-\widebar X_t^j|^2 \leq e\bpi\sum_j \frac{A_{ij}}{\beta}|\widecheck X_t^j-\widebar X_t^j|^2. 
\end{align*} 
Consequently, 
\begin{align}\label{ineq:dBL-M}
d_{\rm BL}(\widecheck M_t^i,\widebar M_t^i)^2 \leq C\Bigl( |\widecheck X_t^i-\widebar X_t^i|^2 + \sum_j \frac{A_{ij}}{\beta}|\widecheck X_t^j-\widebar X_t^j|^2 + \|\Delta_i(t)\|_{\rm BL}^2 \Bigr), \qquad i\notin\cB. 
\end{align}

By~\eqref{eq:eiA} and \eqref{ineq:dBL-M},  we have, for $i\notin\cB$, 
\begin{align*} 
e^A_i(t) \leq C\int_0^t \Bigl( e^A_i(s) + \sum_j \frac{A_{ij}}{\beta}e^A_j(s) + \EE[\|\Delta_i(s)\|_{\rm BL}^2\mid A] \Bigr)ds. 
\end{align*}
Using $D_j^-\leq e\bpi$ for $j\notin\cB$ and $e_j^A(s)\leq C$, we obtain $$ \sum_{i\notin\cB}\sum_j \frac{A_{ij}}{\beta}e_j^A(s) \leq \sum_j D_j^-e_j^A(s) \leq e\bpi\sum_{j\notin\cB}e_j^A(s) + C\sum_{j\in\cB}D_j^-. $$

Summing over $i\notin\cB$, applying Gronwall's inequality, and using $e_i^A(T)\leq C$ on $\cB$ gives 
$$
\frac1N\sum_{i=1}^N e_i^A(T) \leq C\Bigl( \frac1N\sum_{i\in\cB}(1+D_i^-) + \int_0^T\frac1N\sum_{i=1}^N \EE[\|\Delta_i(s)\|_{\rm BL}^2\mid A]\,ds \Bigr). 
$$
Taking expectations and using \eqref{eq:BL-fluctuation}, we conclude that 
$$
\frac1N\sum_{i=1}^N \EE\Bigl[ \sup_{t\leq T}|\widecheck X_t^i-\widebar X_t^i|^2 \Bigr] = \frac1N\sum_{i=1}^N\EE[e_i^A(T)]
\leq C\Bigl( \epsilon^2+R^{-(2+\eta)} +\frac{(1+R/\epsilon)^d}{\beta} +e^{-\bpi\beta/2} \Bigr). 
$$

Choosing $R=\beta^{\frac{2}{(\eta+2)(d+2)+2d}}$ and $\epsilon=\beta^{-\frac{\eta+2}{(\eta+2)(d+2)+2d}}$ makes the first three terms of order $\beta^{-\frac{2(\eta+2)}{(\eta+2)(d+2)+2d}}$ (since $\bpi>0$, the exponential term is of smaller order), which completes the proof.

\end{proof}

As a corollary of Theorem~\ref{prop:sparsification} and Theorem~\ref{theo.main2}, by using the Cauchy--Schwarz and triangle inequalities, the following holds.
\begin{corollary}\label{cor:sparse}
Suppose that Assumption~\ref{assum:2} holds. Define
$$
\widecheck\mu_t^N(dx,u) := \sum_{i=1}^N \mathbf 1_{[(i-1)/N,i/N)}(u)\, \mathcal L(\widecheck X_t^{N,i})(dx).
$$
Let $(N_k)$, $(\phi_k)$ and $\mu_t$ be the subsequence, measure-preserving relabelings and limiting McKean--Vlasov law provided by Theorem~\ref{theo.main2} applied to the mean system with interaction weights $(\pi_{ij}^N\xi_{ij}^N)$. Then, if $\beta_N\to\infty$,  
$$
\lim_{k\to\infty} \sup_{t\in[0,T]} \int_0^1 d_{\rm BL}\Bigl( \widecheck\mu_t^{N_k}(\cdot,\phi_k(u)), \mu_t(\cdot,u) \Bigr)\,du =0. 
$$

\end{corollary}

\appendix 

\section{Proof of Lemma \ref{thm.Theo5}}\label{sec.appenlemma}

In this part we explain how to extend  \cite[Theorem 5]{LS23} to our setting in which the graphon depends also on the position. The proof uses several arguments of \cite{LS23}, the main difference being the derivation of the limit \eqref{moeuqhdsfxkj}.

\begin{proof}[Proof of Lemma \ref{thm.Theo5}]  
Let us define,  for $(\bx,{\bf u})=(x^{N,i},u^{N,i})_{i\in [N]} \in E^N\times [0,1]^N$, with $u^{N,i}\in I^{N,i}$, 
$$
\mu^N_{(\bx,{\bf u})}= \frac{1}{N} \sum_i \delta_{(x^{N,i},u^{N,i})} . 
$$
Then, combining \eqref{notWxi} and \eqref{notWmu},  we have, for $u\in I^{N,i}$, 
\begin{align*}
W_{\xi^N}\mu^N_{\bx, {\bf u}}(x,u)&=\int_{E\times [0,1]} W_{\xi^N} (x,y,u,v) \delta_y \mu^N_{(\bx,{\bf u})}(dy,dv)  \\
&  = \frac{1}{N} \sum_{j=1}^N W_{\xi^N}(x,x^{N,j},u,u^{N,j})\delta_{x^{N,j}}  =   \frac{1}{N} \sum_{j=1}^N \xi_{ij}^N(x,x^{N,j}) \delta_{x^{N,j}}. 
\end{align*}
We now claim that 
\be\label{klhkejndrfg}
\frac{1}{N} \sum_{i=1}^N \E\Bigl[ h(X^{N,i},U^{N,i}, M^{N,i}) \Bigr] =  \int_{E\times [0,1]}  \E\Bigl[ h(x,u, W_{\xi^N}\mu^N_{{\bf X}^N, {\bf U}^N}(x,u))\Bigr]\mu(dx,u)du.
\ee
We note that 
\begin{align*}
&\frac{1}{N} \sum_{i=1}^N \E\Bigl[ h(X^{N,i},U^{N,i}, M^{N,i}) \Bigr]  \\
&  = N^{N-1} \sum_{i=1}^N \int_{\prod_j (E\times I^{N,j})} h(x^{N,i},u^{N,i},\frac{1}{N}\sum_{j=1}^N \xi_{ij}^N(x^{N,i},x^{N,j}) \delta_{x^{N,j}})  \prod_j \mu(dx^{N,j},u^{N,j})du^{N,j} \\ 
&  =  N^N \sum_{i=1}^N  \int_{I^{N,i}} \int_{E} \bigl( N^{-N} \int_{\prod_j (E\times I^{N,j})} h(x,u,\frac{1}{N}\sum_{j=1}^N \xi_{ij}^N(x,x^{N,j}) \delta_{x^{N,j}}) \\& \qquad \qquad  \prod_j \mu(dx^{N,j},u^{N,j})du^{N,j}\bigr) \mu(dx,u)du \\
&  = \int_{E\times [0,1]}  \bigl( N^{N} \int_{\prod_j (E\times I^{N,j})} h(x,u,W_{\xi^N}\mu^N_{\bx, {\bf u}}(x,u))  \prod_j \mu(dx^{N,j},u^{N,j})du^{N,j}\bigr) \mu(dx,u)du \\
& = \int_{E\times [0,1]}  \E\Bigl[ h(x,u, W_{\xi^N}\mu^N_{{\bf X}^N, {\bf U}^N}(x,u))\Bigr]\mu(dx,u)du , 
\end{align*} 
where we use the fact that the $(X^{N,i},U^{N,i})_{i\in [N]}$ are independent for the first equality, and that $\xi_{ii}^N=0$ in the second one. This proves \eqref{klhkejndrfg}. \\

In view of \eqref{klhkejndrfg}, our aim is to show that 
$$
\lim_N \int_{E\times [0,1]}  \E\Bigl[ h(x,u, W_{\xi^N}\mu^N_{{\bf X}^N, {\bf U}^N}(x,u))\Bigr]\mu(dx,u)du= \int_{E\times [0,1]} h(x,u,W\mu(x,u))\mu(dx,u)du, 
$$
or, equivalently, 
$$
\lim_N   \E\Bigl[ h(X,U, W_{\xi^N}\mu^N_{{\bf X}^N, {\bf U}^N}(X,U))\Bigr]=\E\Bigl[h(X,U,W\mu(X,U))\Bigr], 
$$
where we recall that $(X,U)$ is of law $\mu$ and is independent of the $(X^{N,i},U^{N,i})$. For this it is enough to check that $(X,U,W_{\xi^N}\mu^N_{{\bf X}^N, {\bf U}^N}(X,U))$ tends to $(X,U,W\mu(X,U))$ in distribution with a fixed $(X,U)$-marginal random variable.


We first claim that 
\be\label{kebjhsrf}
\mbox{\rm the family $(M^N:= W_{\xi^N}\mu^N_{{\bf X}^N, {\bf U}^N}(X,U))$ is tight in $\mathcal M_+(E)$.}
\ee

{\it Proof of \eqref{kebjhsrf}:} As the measure $(\int_{[0,1]}\mu(dx,u)du)$ is a finite total mass, it is tight: there exists a lower semi-continuous map $\psi: E\to  (0,\infty]$ with compact level-sets such that 
$$
 \int_{E} \psi(x) (\int_{[0,1]}\mu(dx,u)du) <\infty. 
$$
On the other hand,
\begin{align*}
& \E\Bigl[ \int_{E} \psi(x) M^N(dx)\Bigr] =  \E\Bigl[ \frac{1}{N} \sum_{i,j=1}^N {\bf 1}_{U\in I^{N,i}} \psi(X^{N,j}) \xi^N_{ij}(X,X^{N,j})\Bigr] \\
&\qquad  \leq  \frac{\|\xi^N\|_\infty}{N} \sum_{i,j=1}^N  \E\Bigl[  {\bf 1}_{U\in I^{N,i}} \psi(X^{N,j})\Bigr]   \\
&\qquad  = \frac{\|\xi^N\|_\infty}{N} \sum_{i,j=1}^N\E \Bigl[ {\bf 1}_{U\in I^{N,i}}\Bigr] \E \Bigl[ \E\Bigl[ \psi(X^{N,j})\ |\ U^{N,j}\Bigr]\Bigr] \qquad\mbox{\rm (as $U$ and $(X^{N,j},U^{N,j})$ are independent)}\\
&\qquad  =  \frac{\|\xi^N\|_\infty}{N}  \Bigl(\sum_{i=1}^N\Proba [U\in I^{N,i}]\Bigr) \Bigl( \sum_{j=1}^N \E \Bigl[\int_{E} \psi(x)\mu(dx, U^{N,j})\Bigr] \Bigr)\qquad\mbox{\rm (by the law of $X^{N,j}$ given $U^{N,j}$)}\\
&\qquad  = \frac{\|\xi^N\|_\infty}{N}  \Bigl( \sum_{j=1}^N N \int_{I^{N,j}} \int_{E} \psi(x)\mu(dx,u)du \Bigr) \\
&\qquad  = \|\xi^N\|_\infty \int_{E} \psi(x) ( \int_{[0,1]}\mu(dx,u)du) <\infty. 
\end{align*} 
  This implies that, for any $\ep>0$, there exists $\lambda_\ep>0$ such that 
  $$
  \Proba\Bigl[ \int_E \psi(x) M^N(dx) > \lambda_\ep \Bigr] \leq \ep.
$$
Note that the set 
$$
E(\lambda_\ep) = \Bigl\{ m\in \mathcal M_+(E), \; \int_E \psi(x)m(dx) \leq \lambda_\ep \Bigr\}
$$
is compact as $\psi$ is lower semi-continuous with compact level sets. This proves \eqref{kebjhsrf}. Note that the family $(X,U,M^N)$ is also tight since the law of $(X,U)$ is fixed. \\

Let $(X,U,\bar \mu)$ be a (possibly random) limit in distribution of $(X,U,W_{\xi^N}\mu^N_{{\bf X}^N, {\bf U}^N}(X,U))$ (up to a subsequence denoted in the same way). Our aim is to show that $\mathcal L(X,U,\bar \mu)= \mathcal L(X,U,W\mu(X,U))$, which will complete the proof. To prove this, 
we have to check that, for any test function $\phi\in C^0_b(\mathcal M_+(E))$ and measurable bounded $g:E\times[0,1]\to\mathbb{R}$, 
\be\label{moeuqhdsfxkj}
\E\Bigl[g(X,U)\phi(W_{\xi^N}\mu^N_{{\bf X}^N, {\bf U}^N}(X,U))\Bigr] \to \E\Bigl[ g(X,U)\phi(W\mu(X,U))\Bigr].
\ee
It is known that we only need to check \eqref{moeuqhdsfxkj} when $\phi$ is a monomial of the form (for some $M\in \mathbb N$ and $h_k\in C^0_b(E)$, $k\in [M]$) 
\be\label{monomial}
\phi(m)= \prod_{k=1}^M \int_E h_k(x)m(dx), \qquad \forall m\in \mathcal M_+(E).
\ee
By the Stone--Weierstrass theorem on compact subsets, together with tightness and the uniform bound on total masses, it is enough to establish \eqref{moeuqhdsfxkj} for the monomials in \eqref{monomial}.
If $\phi$ is as in  \eqref{monomial}, 
\begin{align*}
&\E\Bigl[g(X,U)\phi(W_{\xi^N}\mu^N_{{\bf X}^N, {\bf U}^N}(X,U))\Bigr] \\
& = \E\Bigl[g(X,U)\prod_{k=1}^M\Bigl( \int_E h_k(y) W_{\xi^N}\mu^N_{{\bf X}^N, {\bf U}^N}(X,U))(dy)\Bigr) 
\Bigr] \\ 
&=\frac 1 {N^M}\E\Bigl[g(X,U)\prod_{k=1}^M\Bigl( \sum_{j=1}^N h_k(X^{N,j}) W_{\xi^N}(X,X^{N,j},U,U^{N,j}) \Bigr)
\Bigr].
  \end{align*}
   Let us denote $\mathcal{A}_M^N$ be the set of all possible arrangements $j_1, \ldots, j_M$ in $[N]$ that are mutually different. As the $(X^{N,j},U^{N,j})$ are independent and are independent of $(X,U)$ and as  $W_{\xi^N}$ and $h_k,k\in[M]$ are bounded, we get {
\begin{align}\label{eq:k_estimate}
&  \E\Bigl[g(X,U)\phi(W_{\xi^N}\mu^N_{{\bf X}^N, {\bf U}^N}(X,U))\Bigr]  \notag\\
& = \frac{1}{N^M} \E\Bigl[g(X,U)\E\Bigl[ \prod_{k=1}^M\Bigl( \sum_{j=1}^N h_k(X^{N,j}) W_{\xi^N}(X,X^{N,j},U,U^{N,j}) \Bigr) \; \Bigl| \; (X,U)\Bigr]  \Bigr]\notag \\
&=\frac{1}{N^M} \E\Bigl[g(X,U)\E\Bigl[\Bigl(\sum_{j_1,\ldots,j_M\in\mathcal{A}_M^N}+\sum_{j_1,\ldots,j_M\in[N]^M\setminus\mathcal{A}_M^N}\Bigr)\notag\\
& \qquad \qquad \qquad \qquad \qquad 
\prod_{k=1}^M h_k(X^{N,j_k}) W_{\xi^N}(X,X^{N,j_k},U,U^{N,j_k})\; \Bigl| \; (X,U)\Bigr]  \Bigr]\notag \\
&  = \frac{1}{N^M} \E\Bigl[g(X,U)\prod_{k=1}^M \Bigl(\sum_{j=1}^N \E\Bigl[h_k(X^{N,j}) W_{\xi^N}(X,X^{N,j},U,U^{N,j}) \; \Bigl | \; X, U\Bigr]  \Bigr) \Bigr] +O(1/N) \notag\\
&= \frac{1}{N^M} \E\Bigl[g(X,U)\sum_{i=1}^N {\bf 1}_{U\in I^{N,i}} \prod_{k=1}^M\Bigl(N\sum_{j=1}^N \int_{E\times I^{N,j}} h_k(y) \xi^N_{i,j}(X,y)\mu(dy,v)dv    \Bigr)  \Bigr] +O(1/N) \notag\\ 
& =  \int_{E\times [0,1]}g(x,u) \prod_{k=1}^M\Bigl(\int_{E\times [0,1]} h_k(y) W_{\xi^N}(x,y,u,v)\mu(dy,v)dv    \Bigr)
  \mu(dx,u)du +O(1/N),
\end{align}}
where in the third equality we use the fact that the cardinality of $[N]^M\setminus\mathcal{A}^N_M$ is $O(N^{M-1})$. We also used the fact that the law of $X^{N,j}$ given $U^{N,j}$ is $\mu(dx,U^{N,j})$ for the forth equality. 


 We now argue by induction on $M$ to show \eqref{moeuqhdsfxkj}. We start with $M=2$; the case $M=1$ follows similarly. Denote by $\phi_k$ for $\phi$ when $M=k$. First, we note that by adding and subtracting terms, we have {
\begin{align*} 
&  \E\Bigl[g(X,U)\phi_2(W_{\xi^N}\mu^N_{{\bf X}^N, {\bf U}^N}(X,U))\Bigr]  \\
& =  \int_{E\times [0,1]}g(x,u)\Bigl(\int_{E\times [0,1]} h_1(y) W(x,y,u,v)\mu(dy,v)dv    \Bigr)\\
&\qquad \qquad
\Bigl(\int_{E\times [0,1]} h_2(y) W(x,y,u,v)\mu(dy,v)dv    \Bigr)  \mu(dx,u)du+O(1/N)  \\
& \quad +\int_{E\times [0,1]}g(x,u) \Bigl(\int_{E\times [0,1]} h_1(y) (W_{\xi^N}-W)(x,y,u,v)\mu(dy,v)dv    \Bigr)\\
&\qquad \qquad
\Bigl(\int_{E\times [0,1]} h_2(y) W_{\xi^N}(x,y,u,v)\mu(dy,v)dv    \Bigr)  \mu(dx,u)du \\
& \quad + \int_{E\times [0,1]}g(x,u) \Bigl(\int_{E\times [0,1]} h_1(y) W(x,y,u,v)\mu(dy,v)dv \Bigr) \\
&\qquad \qquad \Bigl(\int_{E\times [0,1]} h_2(y) (W_{\xi^N}-W)(x,y,u,v)\mu(dy,v)dv    \Bigr)  \mu(dx,u)du 
  \end{align*}}

Using assumption \eqref{Hypdomination}, let us denote by $f(\cdot,u)$ the Radon-Nikodym density of $\mu(\cdot,u)$ with respect to the reference measure $\bar{\rho}$. Then we have { 
\begin{align*} 
&\Bigl|  \E\Bigl[g(X,U)\phi_2(W_{\xi^N}\mu^N_{{\bf X}^N, {\bf U}^N}(X,U))\Bigr]  -  \E\Bigl[g(X,U)\phi_2(W\mu(X,U))\Bigr] \Bigr|  \\
&= \Bigl|  \E\Bigl[g(X,U)\phi_2(W_{\xi^N}\mu^N_{{\bf X}^N, {\bf U}^N}(X,U))\Bigr]  -  \int_{E\times [0,1]}g(x,u) \Bigl(\int_{E\times [0,1]} h_1(y) W(x,y,u,v)\mu(dy,v)dv    \Bigr)\\
&\qquad \qquad \Bigl(\int_{E\times [0,1]} h_2(y) W(x,y,u,v) \mu(dy,v)dv    \Bigr)  \mu(dx,u)du \Bigr| +O(1/N) \\
& \leq \|g\|_{\infty}\|h_2\|_\infty \|W_{\xi^N}\|_\infty \int_{ E\times [0,1]} \Bigl| \int_{ E\times [0,1]}  (W_{\xi^N}-W)(x,y,u,v) h_1(y)f(y,v)dv \bar \rho(dy)    \Bigr| f(x,u) du \bar \rho(dx) \\
&+\|g\|_{\infty}\|h_1\|_\infty\|W\|_\infty \int_{ E\times[0,1]} \Bigl| \int_{ E\times [0,1]}  (W_{\xi^N}-W)(x,y,u,v) h_2(y)f(y,v)dv  \bar \rho(dy)    \Bigr|  f(x,u) du \bar \rho(dx) \\ 
&+O(1/N) =\|g\|_{\infty} [(\|h_2\|_\infty \|W_{\xi^N}\|_\infty) I_{N}+(\|h_1\|_\infty\|W\|_\infty) II_{N}] + O(1/N).
  \end{align*}}
We finally show that $I_{N}\to 0$. The proof for $II_{N}\to 0$ will be similar.   As $\bar \rho$ is $\sigma-$finite, there is an increasing sequence of  Borel sets $(E_k)$ such that $\bigcup_k E_k=E$ and $ \bar \rho(E_k)<\infty$ for each $k$. As $\bar \rho$ is a Borel measure, for each $k$, there is a compact subset $K_k$ of $E$ such that $K_k\subset E_k$ and $\bar \rho(E_k\backslash K_k) \leq 1/ (k(\bar \rho(E_k)+1))$. Note for later use that $\bar \rho\otimes \bar \rho(E_k^2\backslash K_k^2)\leq 2/k$. Then,  for any $M>0$,
{\begin{align}\label{eq:I_N}
\begin{aligned}
&I_N \leq   \int_{ K_k\times K_k} \int_{[0,1]} \Bigl|\int_{[0,1]} (W_{\xi^N}-W)(x,y,u,v)h_1(y) (f(y,v)\wedge M) dv    \Bigr| (f(x,u)\wedge M) du \bar \rho(dy)  \bar \rho(dx) \\
&   + \int_{ (E_k)^2\backslash (K_k)^2} \int_{[0,1]} \Bigl|\int_{[0,1]} (W_{\xi^N}-W)(x,y,u,v)h_1(y) (f(y,v)\wedge M) dv    \Bigr| (f(x,u)\wedge M) du \bar \rho(dy)  \bar \rho(dx) \\
&   \quad+ \int_{ E^2\backslash (E_k)^2} \int_{[0,1]} \Bigl|\int_{[0,1]} (W_{\xi^N}-W)(x,y,u,v)h_1(y) (f(y,v)\wedge M) dv    \Bigr| (f(x,u)\wedge M) du \bar \rho(dy)  \bar \rho(dx) \\
&   \quad +
2(\|W\|_\infty+\|W_{\xi^{N}}\|_\infty)\| h_1\|_\infty  \int_{ E\times [0,1]} (f(x,u) -f(x,u)\wedge M) du \bar \rho(dx) \\
&  \leq 2\sup_{x,y\in K_k} \|(W_{\xi^N}-W)(x,y,\cdot,\cdot)\|_{_{\square}}  \sup_{y,v}\Bigl| h_1(y) (f(y,v)\wedge M) \Bigr| \sup_{x,u}\Bigl| f(x,u)\wedge M\Bigr| ( \bar \rho(E_k))^2 \\
&  \quad +   \|(W_{\xi^N}-W)\|_\infty \sup_{y,v}\Bigl| h_1(y) (f(y,v)\wedge M) \Bigr| \sup_{x,u}\Bigl| f(x,u)\wedge M\Bigr| \ \bar \rho\otimes \bar \rho( E_k^2\backslash K_k^2) \\
& \quad  + (\sup_{N'} \|W_{\xi^{N'}}\|_\infty+\|W\|_\infty)\|h_1\|_\infty \int_{ E^2\backslash (E_k)^2} \int_{[0,1]^2} f(y,v)    f(x,u) dv du \bar \rho(dy)  \bar \rho(dx) \\
&  \quad +
2(\|W\|_\infty+\sup_{N'}\|W_{\xi^{N'}}\|_\infty)\| h_1\|_\infty  \int_{ E\times [0,1]} (f(x,u) -f(x,u)\wedge M) du \bar \rho(dx). 
\end{aligned}
  \end{align}}
We first  let  $N\to \infty$ (and use here our assumption \eqref{HypCvGraphon}), then $k\to\infty$ and finally $M\to\infty$ to infer (by Lebesgue dominated convergence for the last two terms, since we have $\int_{E\times [0,1]}f(x,u) \bar \rho(dx)du<\infty$) that $I_N\to 0$. Arguing in the same way of the term $II_N$, we obtain that 
\begin{align}\label{eq:convg_2} 
\Bigl|\E\Bigl[g(X,U)\phi_k(W_{\xi^N}\mu^N_{{\bf X}^N, {\bf U}^N}(X,U))\Bigr]  - \E\Bigl[g(X,U)\phi_k(W\mu(X,U))\Bigr] \Bigr| \longrightarrow 0, 
\end{align}
and $I^{\phi,k}_N\to 0$ for $k=2$, where
\begin{align}
  I^{\phi,k}_N:=& \int_{E\times [0,1]} \Bigl|\prod_{l=1}^k\Bigl(\int_{E\times [0,1]} h_\ell(y) W_{\xi^N}(x,y,u,v)\mu(dy,v)dv    \Bigr)  \nonumber\\
  & \qquad  \qquad -\prod_{l=1}^k\Bigl(\int_{E\times [0,1]} h_\ell(y) W(x,y,u,v)\mu(dy,v)dv    \Bigr)\Bigr|
  \mu(dx,u)du.
  \label{eq:phi_k}
\end{align} 
Assume now that \eqref{eq:convg_2} holds for $k\geq 2$. We prove \eqref{eq:convg_2} also holds for $k+1$. We define 
{\begin{align}\label{eq:h_k}
  I^{h,k+1}_N: = \int_{E\times [0,1]}\Bigl| \int_{E\times [0,1]} h_{k+1}(y) (W_{\xi^N}- W)(x,y,u,v)\mu(dy,v)dv \Bigr|
  \mu(dx,u)du,
\end{align}}which goes to $0$ as $N\to \infty$ by the above estimate for $I_N$ (see \eqref{eq:I_N}). 
By similar arguments and using \eqref{eq:k_estimate}, we have 
\begin{align*} 
&\Bigl| \E\Bigl[g(X,U)\phi_{k+1}(W_{\xi^N}\mu^N_{{\bf X}^N, {\bf U}^N}(X,U))\Bigr]  -  \E\Bigl[g(X,U)\phi_{k+1}(W\mu(X,U))\Bigr] \Bigr|  \\
&\leq \Bigl|  \E\Bigl[g(X,U)\big(\phi_{k}(W_{\xi^N}\mu^N_{{\bf X}^N, {\bf U}^N}(X,U))-\phi_{k}(W\mu(X,U))\big)\langle h_{k+1},W_{\xi^N}\mu^N_{{\bf X}^N, {\bf U}^N}(X,U)\rangle\Bigr]\Bigr|\\
& \quad +\Bigl| \E\Bigl[g(X,U)\langle h_{k+1}, W_{\xi^N}\mu^N_{{\bf X}^N, {\bf U}^N}(X,U)-W\mu(X,U)\rangle\phi_{k}(W\mu(X,U))\Bigr] \Bigr| \\
& \leq  C\|g\|_{\infty}\|h_{k+1}\|_\infty I^{\phi,k}_{N}+C\|g\|_{\infty}\prod_{l=1}^k\|h_\ell\|_\infty I^{h,k+1}_{N} + O(1/N).
\end{align*}
Similarly, by the same decomposition of the products, we have 
$$
I_N^{\phi,k+1} \leq C\|h_{k+1}\|_\infty I_N^{\phi,k} +C\prod_{\ell=1}^k\|h_\ell\|_\infty I_N^{h,k+1} \longrightarrow 0.
$$
Hence in view of the induction assumption, combined with the boundedness of all $h_\ell, \ell\in[k+1]$, letting $N\to \infty$, we conclude that \eqref{eq:convg_2} also holds for $k+1$. This completes the induction. Therefore, we have shown for any monomial test function $\phi$ with finite order $M$, \eqref{moeuqhdsfxkj} to hold true.    
\end{proof}

\section{A compactness result for colored graphons}\label{sec.appencoloredgr}

In this part we fix a Polish  space $(X,d)$ and let $(x_n)_{n\in \mathbb N}$ be a dense sequence in $X$. Let us also fix a constant $C_0>0$ and a dimension $\ell\in \mathbb N$, $\ell\geq 1$. We consider the set $\mathcal F$ of maps $f:X\to \R^\ell$ such that 
$$
|f(x)| + \frac{|f(x)-f(y)|}{d(x,y)} \leq C_0\qquad \forall x,y\in X, \; x\neq y, 
$$
and the set  $\mathcal M$  of (nonnegative) measures $m$ on $\R^d$ such that 
\be\label{appen.momentbound}
\int_{ \R^d} (1+|x|)m(dx)\leq C_0.
\ee
We endow $\mathcal F$ with the distance 
$$
d_{\mathcal F}(f,g) = \sum_{n=1}^\infty 2^{-n} |f(x_n)-g(x_n)|
$$
and $\mathcal M$ with the bounded Lipschitz distance $d_{\rm BL}$. Note that $\mathcal F$ and $\mathcal M$ are convex, and compact for these distances. 

We consider the set of colored graphons $\mathcal W$ taking their values in $\mathcal F\times \mathcal M$: namely, we say that $(W,m)$  belongs to $\mathcal W$ if $W:X\times [0,1]^2\to \R^\ell$ is measurable with $W(\cdot,u,v)\in \mathcal F$ for a.e. $u,v\in [0,1]$, and $m\in \mathcal M_+(\R^d\times [0,1]^2)$ is such that its marginal with respect to the last two variables is the Lebesgue measure on $[0,1]^2$ and its disintegration with respect to these last two marginals satisfies $m(\cdot,u,v)\in \mathcal M$ for a.e. $u,v\in [0,1]$.   
From now on, we identify two maps of $\mathcal W$ which are equal for a.e. $(u,v)$. Note that $\mathcal W$ is convex. Our goal is to show that $\mathcal W$ is compact (up to relabeling) for the following cut distance.  
Given $(W,m),(W',m')\in \mathcal W$, we define the cut distance between $(W,m)$ and $(W',m')$ as
\be\label{def.bfdsquare}
{\bf d}_{\square}((W,m),(W',m')) = {\bf d}_{\square,W}(W,W') +{\bf d}_{\square,m}(m,m'), 
\ee
where 
\begin{align*}
{\bf d}_{\square,W}(W,W') & = \sum_{n=1}^\infty 2^{-n}\sup_{h=1, \dots, l} \sup_{S,T\subset [0,1]}  \Bigl|\int_{S\times T} (W_h(x_n,u,v)- W'_h(x_n,u,v))dudv\Bigr| \\
& = \sum_{n=1}^\infty 2^{-n} \sup_{h=1,\dots, l} d_{\square}(W_h(x_n,\cdot,\cdot),  W'_h(x_n,\cdot,\cdot)),
\end{align*}
where $d_{\square}$ is the usual graphon distance \cite{Lo12}, and 
\begin{align*}
{\bf d}_{\square,m}(m,m') = \sup_{S,T\subset [0,1]} d_{\rm BL} \Bigl( \int_{S\times T} m(dx,u,v)dudv, \int_{S\times T} m'(dx,u,v)dudv\Bigr).
\end{align*}
 It is clear  that ${\bf d}_{\square}$ is a distance on $\mathcal W$ since $d_{\square}$ is a distance on standard graphons and ${\bf d}_{\square,BL}$ is a distance on measure-valued graphons  \cite[Proposition 3.9]{ADW23}.\\

Let $\bar S_{[0,1]}$ be the set of  measure preserving maps from $[0,1]$ to $[0,1]$ and $ S_{[0,1]}$ its  subset made of bijections. 
Given  $\phi\in \bar S_{[0,1]}$ and $(W,m)\in \mathcal W$, we set 
$$
W^\phi(x,u,v):= W(x,\phi(u),\phi(v)), \qquad m^\phi(dx,u,v)= m(dx,\phi(u),\phi(v))
$$
and note that $(W^\phi,m^\phi)\in \mathcal W$. We then define the unlabeled cut distance $\boldsymbol{\delta}_{\square}$ by 
$$
\boldsymbol{\delta}_{\square} ((W,m),(U,n))= \inf_{\phi,\psi\in \bar S_{[0,1]}} {\bf d}_{\square}((W^\phi,m^\phi),(U^\psi,n^\psi)). 
$$
Define $\widetilde{\mathcal W}$ as the quotient space $\mathcal W/\sim$, where we say that $(U,n)\sim (W,m)$ if $\boldsymbol{\delta}_{\square} ((W,m),(U,n))=0$. 

\begin{lemma}  For any $(W,m),(U,n)\in \mathcal W$, we have 
\begin{align*}
\boldsymbol{\delta}_{\square}((W,m),(U,n))& = \min_{\phi,\psi\in \bar S_{[0,1]}} {\bf d}_{\square} ((W^\phi,m^\phi), (U^\psi,n^\psi)) \\
& = \inf_{\phi\in S_{[0,1]}} {\bf d}_{\square} ((W^\phi,m^\phi), (U,n))
 = \inf_{\phi\in S_{[0,1]}} {\bf d}_{\square} ((W,m),(U^\phi,n^\phi)).
\end{align*}
Moreover $\boldsymbol{\delta}_{\square}$ is a distance on $\widetilde{\mathcal W}$.  If $(U,n) \sim (W,m)$, then there are $\phi,\psi: [0,1]\to[0,1]$ measure preserving such that $W^\phi=U^\psi$ and  $m^\phi=n^\psi$. 
\end{lemma} 

For the proof, which is based on the fact that colored graphons can be approximated by step-graphons (see below), we refer to \cite[Appendix A]{BCLSV08} (see also \cite[Theorem 8.13]{Lo12} or \cite[Theorem 3.17]{ADW23}).   \\  

The main result of this part is the following compactness property, which is close to the classical compactness result on graphons \cite{Lo12} and to the more recent one for  measure graphons  \cite[Theorem 5.1]{ADW23}:

\begin{proposition}\label{prop.compactnessgraphonBIS}
The space $(\widetilde{\mathcal W}, \boldsymbol{\delta}_{\square})$ is compact. In order words, if $(W^N,m^N)$ is a sequence of $\mathcal W$, then there exists  $(W,m)\in \mathcal W$, a subsequence $(N_k)$ and a sequence of measure preserving  bijections $\phi_k:[0,1]\to[0,1]$ such that $(W^{N_k, \phi_k},m^{N_k, \phi_k})$ converges to $(W,m)$ in ${\bf d}_\square$. 
\end{proposition} 

We only sketch the proof of the proposition, as it mostly relies on arguments from \cite{Lo12} and \cite{ADW23}. We start with a few remarks. First we note that the convergence is ``smooth'' in cut-distance: 

\begin{lemma}\label{lem.dsquaresmoothBIS} If the $(W^N,m^N)$ and $(W,m)$ belong to $\mathcal W$ and if, for a.e. $(u,v)$, for any $x\in X$, and  $\phi\in C^0_b(\R^d)$, $(W^N(x,u,v), \langle m^N(\cdot, u,v),\phi\rangle)$ converges to $(W(x,u,v), \langle m(\cdot, u,v),\phi\rangle)$, then $(W^N,m^N)$ converges to $ (W,m)$ in ${\bf d}_{\square}$.
\end{lemma} 

\begin{proof} For the $m$ component, the result is just \cite[Lemma 3.12]{ADW23} which says that, under the conditions above, ${\bf d}_{\square,BL}(m^n,m)\to 0$. On the other hand, as for each  $n\in \mathbb N$ and $h\in [\ell]$, $(W^N_h(x_n,u,v))_{N}$ converges to $W_h(x_n,u,v)$ for a.e. $(u,v)$, one easily checks that $(W^N_\ell(x_n,\cdot,\cdot))$ converges in $d_{\square}$ to $W_\ell(x,\cdot, \cdot)$. Thus, by dominate convergence, $\lim {\bf d}_{\square, W} (W^N, W)= 0$ and therefore $(W^n,m^n)$ converges to $W$ in ${\bf d}_{\square}$.
\end{proof} 

We now define the stepping operator: let $(W,m) \in \mathcal W$ and $\mathcal P = \{S_1,\dots , S_k\}$ be a finite partition of $[0, 1]$. The  step-function $(W,m)_{\mathcal P}=(W_{\mathcal P},m_{\mathcal P})$ adapted to the partition $\mathcal P$ by averaging $(W,m)$ over the partition subsets is given by:
$$
(W_{\mathcal P}(\cdot, u,v), m_{\mathcal P}(\cdot, u,v))  =\frac{1}{\lambda (S_i)\lambda(S_j)} \int_{S_i\times S_j} (W(\cdot,u',v'), m(\cdot, u',v')) du'dv' \; {\rm if} \; (u,v)\in S_i\times S_j,
$$
with $W_{\mathcal P}(u,v,\cdot) =0$ if $\lambda (S_i)=0$ or $\lambda(S_j)=0$ ($\lambda$ being the Lebesgue measure on $[0,1]$). \\

We use the following properties.
\begin{itemize}
\item The stepping operator is $1-$Lipschitz: if $(W,m),(U,n) \in \mathcal W$ and $\mathcal P$ is a finite partition of $[0, 1]$, then 
$$
{\bf d}_{\square}((W,m)_{\mathcal P},(U,n)_{\mathcal P})\leq {\bf d}_{\square}((W,m),(U,n)).
$$
(since the same property for usual graphons and measure valued-graphons holds \cite[Lemma 4.11]{ADW23}). 
\item If $W \in \mathcal W$ and $(\mathcal P_n)$ is a refining sequence of finite partitions of [0, 1] that generates the Borel $\sigma-$field on $[0, 1]$, then $((W_{\mathcal P_n}, m_{\mathcal P_n}))$ converges to $(W,m)$ in ${\bf d}_{\square}$ (see for instance \cite[Lemma 4.5]{ADW23}, with same proof).

\item The space $(\widetilde{\mathcal W}, \boldsymbol{\delta}_{\square})$ is separable (see \cite[Proposition 4.6]{ADW23}, same proof). 
\end{itemize}

A key argument for the proof of Proposition \ref{prop.compactnessgraphonBIS} is the fact that the distance ${\bf d}_{\square}$ is weakly regular: 

\begin{lemma}\label{lem.weakregu} For every $\ep> 0$, there exists an integer $ r\geq 1$, such that for every kernel $(W,m) \in \mathcal W$, and for every finite partition $\mathcal Q$ of $[0, 1]$, there exists a finite partition $\mathcal P$ of $[0, 1]$ that refines $\mathcal Q$ such that:
$$
|\mathcal P| \leq  r|\mathcal Q| \qquad  {\rm and}\qquad {\bf d}_{\square}((W,m),(W_{\mathcal P},m_{\mathcal P})) <\ep.
$$
\end{lemma}

The proof is the same as for \cite[Proposition 4.13]{ADW23}, which reduces the problem to finite-dimensional valued-graphons and then uses \cite[Lemma 9.9]{Lo12}. The final step towards the proof of Proposition \ref{prop.compactnessgraphonBIS} is the following key lemma, which is an adaptation of  \cite[Lemma 8.1]{ADW23}: 

\begin{lemma}\label{lem.keycompact} Let $(W^N,m^N)$ in $\mathcal W$. Let also $(\mathcal P_{N,k})$ be partitions of $[0,1]$ such that 
\begin{itemize}
\item[(i)] $\mathcal P_{N,k+1}$ is a refinement of $\mathcal P_{N,k}$;
\item[(ii)] the diameter of $\mathcal P_{N,k}$ is less than $2^{-k}$ and $|\mathcal P_{N,k}| \leq m_k$ (where $m_k$ does not depend on $N$);
\item[(iii)] ${\bf d}_{\square}((W^N,m^N), (W^{ N},m^{ N})_{\mathcal P_{N,k}})\leq 1/(k+1)$. 
\end{itemize}
Then there exists a subsequence $(N_\ell)$ and $(W,m)\in\mathcal W$ such that $(W^{N_\ell},m^{N_\ell})$ converges to $(W,m)$ in $\boldsymbol{\delta}_{\square}$. 
\end{lemma}

\begin{proof} We follow the regularity and martingale argument in \cite[Lemma 8.1]{ADW23} step by step.  \\ 
 {\bf Step 1:} According to \cite[Lemma 8.2]{ADW23}, we can assume without loss of generality (up to a rearrangement $\phi_N$ that does not depend on $k$) that the partition $\mathcal P_{N,k}$ are made of intervals. \\
{\bf Step 2:} Let us set $(W^{N,k},m^{N,k})= (W^N,m^N)_{\mathcal P_{N,k}}$. As in \cite{ADW23}, one can show that there exists a subsequence $(N_\ell)_{\ell\in \mathbb N}$ such that for every $k \in \mathbb  N$,  the subsequence $(W^{N_\ell, k}(\cdot, u,v), m^{N_\ell, k}(\cdot, u,v))_{\ell\in \mathbb N}$ converges as $\ell\to\infty$ in $\mathcal F\times \mathcal M$, a.e. in $(u,v)$, 
to a limit, say $(U^k(\cdot, u,v),n^k(\cdot, u,v))$, which is a stepfunction adapted to a partition $\mathcal P_k$ with $m_k$ elements
(some elements might be empty sets): indeed, the proof of \cite{ADW23} only uses the compactness of the underlying space, i.e., in our setting, the fact that $\mathcal F\times \mathcal M$ is compact.  \\
{\bf Step 3:} The key point is now to check that the $(U^k,n^k)_{k\in\mathbb N}$ converge to a limit $(U,m)\in\mathcal W$ almost everywhere on $[0,1]^2$. As our setting is much simpler than the one of \cite{ADW23}, we just need to check the last argument of that proof (namely (3d) of \cite{ADW23}). We know that the partition $\mathcal P_{k+1}$ is a refinement of $\mathcal P_k$ for any $k$ by construction and that $(U^k,n^k)=(U^\ell,n^\ell)_{\mathcal P_k}$ for any $\ell\geq k$ (this point is detailed in \cite{ADW23}). Let $Z_1$ and $Z_2$ be independent random variables with uniform law on $[0,1]$. Then, for any $x\in X$ and any $1$-Lipschitz map $\phi:\R^d\to[-1,1]$, $(U^k(x,Z_1,Z_2),\langle\phi,n^k(dx,Z_1,Z_2)\rangle)_{k\in\mathbb N}$ is a bounded martingale for the filtration $(\mathcal F_k)_{k\in\mathbb N}$, where the $\sigma$-field $\mathcal F_k$ is generated by the events $\{Z_1\in S_{k,i}\}\cap\{Z_2\in S_{k,j}\}$ for $1\leq i,j\leq m_k$ and $S_{k,l}\in\mathcal P_k$. Thus $(U^k(x,Z_1,Z_2),\langle\phi,n^k(dx,Z_1,Z_2)\rangle)$ converges a.s. to a random variable $(U(x,Z_1,Z_2),F(\phi,Z_1,Z_2))$. The set of a.s. convergence can be chosen independent of $x\in X$ and of $\phi$ thanks, on the one hand, to the separability of $X$ and the uniform Lipschitz bound on the $U^k(\cdot,Z_1,Z_2)$ and, on the other hand, to the fact that the set of $1$-Lipschitz maps $\phi:B_R\to[-1,1]$ is compact for any $R>0$ and the $n^k$ satisfy the moment estimate \eqref{appen.momentbound}. In addition, it is clear that $U(\cdot,Z_1,Z_2)$ belongs to $\mathcal F$ a.s.. By compactness of $\mathcal M$ and since bounded Lipschitz maps separate measures, there exists a unique limit $m(\cdot,u,v)\in\mathcal M$ of $n^k(\cdot,u,v)$ for a.e. $(u,v)$, such that $F(\phi,u,v)=\langle\phi,m(dx,u,v)\rangle$. The limiting kernel is measurable and has unit mass for a.e. $(u,v)$. Thus $(U,m)\in\mathcal W$. By Lemma \ref{lem.dsquaresmoothBIS} on the smoothness of ${\bf d}_{\square}$, this implies the convergence of $(U^k,n^k)$ to $(U,m)$ in ${\bf d}_{\square}$. \\
{\bf Step 4:} Combining (iii) with Steps 2 and 3 and using Lemma \ref{lem.dsquaresmoothBIS}, we obtain, for any $k$, 
$$\limsup_{\ell\to\infty} \boldsymbol{\delta}_{\square} \bigl((W^{N_\ell},m^{N_\ell}),(U,m)\bigr) \leq \frac{1}{k+1} +{\bf d}_{\square}\bigl((U^k,n^k),(U,m)\bigr).$$ 
Letting $k\to\infty$ completes the proof. 
\end{proof}

\begin{proof}[Proof of Proposition \ref{prop.compactnessgraphonBIS}] Let $(W^N,m^N)$ be a sequence in $\mathcal W$. We just need to build the family $(\mathcal P_{N,k})$ as in Lemma \ref{lem.keycompact}. This can be done by induction on $k$ by using the weak regularity of ${\bf d}_{\square}$ (Lemma \ref{lem.weakregu}), starting at each step from the common refinement of $\mathcal P_{N,k-1}$ and the dyadic partition of mesh $2^{-(k+1)}$. This ensures that the diameter condition in (ii) holds and that the cardinality of $\mathcal P_{N,k}$ is bounded independently of $N$. The conclusion follows from Lemma \ref{lem.keycompact}. \end{proof}

\paragraph{Acknowledgments.}
H. Amini gratefully acknowledges NSF support through award \# 2534856. P. Cardaliaguet was partially supported by the Agence Nationale de la Recherche (ANR), project ANR-22-CE40-0010 COSS. The work was completed during the period when P. Cardaliaguet was hosted by the INRIA project team MATHRISK, that he wishes to thank warmly.

\bibliographystyle{abbrv}
\bibliography{references}

\end{document}